\documentclass[11pt]{article}
\usepackage[T1]{fontenc}
\usepackage[margin=1.12in]{geometry}
\usepackage{amsmath,amssymb,amsthm}
\usepackage[hidelinks]{hyperref}
\hypersetup{pdftitle={Fra\"iss\'e limits of hereditary classes with free amalgamation are pseudofinite},
  pdfauthor={Connor M. Lockhart}}
\newtheorem{theorem}{Theorem}[section]
\newtheorem{proposition}[theorem]{Proposition}
\newtheorem{lemma}[theorem]{Lemma}
\newtheorem{corollary}[theorem]{Corollary}
\newtheorem{conjecture}[theorem]{Conjecture}
\theoremstyle{definition}
\newtheorem{definition}[theorem]{Definition}
\newtheorem{example}[theorem]{Example}
\theoremstyle{remark}
\newtheorem{remark}[theorem]{Remark}
\newcommand{\cK}{\mathcal K}
\title{Fra\"iss\'e limits of hereditary classes\\with free amalgamation are pseudofinite}
\author{Connor M. Lockhart}
\date{December 15, 2026}
\begin{document}
\maketitle
\begin{abstract}
We prove that the Fra\"iss\'e limit of every hereditary
class of finite structures with free amalgamation in a finite
relational language is pseudofinite. Following Carter's construction
for the Henson graphs \cite[\S2]{Carter}, we realize one-point
extensions in a finite auxiliary structure. When the class has only
finitely many minimal obstructions, we retain the required extensions
in a substructure belonging to the class. The key is to construct
maps onto the one-point extensions that fix the base and embed
each irreducible substructure of their domains. In general, to obtain
agreement with the limit through quantifier rank $d$, we forbid only
those minimal obstructions for the class that have at most $d$ elements.
Applying the theorem to oriented graphs omitting tournaments gives
$2^{\aleph_0}$ pairwise elementarily inequivalent homogeneous oriented
graphs with the finite submodel property, answering Cherlin's
Problems~5--7 \cite[\S2]{Cherlin}.
\end{abstract}

\section{Introduction}\label{sec:henson}

An infinite structure is pseudofinite if each first-order sentence
true in it has a finite model. Cherlin opened his paper on finite
homogeneity by asking whether there are uncountably many pseudofinite
$\aleph_0$-categorical structures \cite[Introduction, Problem~1]{Cherlin}.
In Problem~5 he asked whether one can find uncountably many such
structures in a single finite language.
He proposed looking first among homogeneous structures and, more
specifically, among the generic oriented graphs obtained by forbidding
families of finite tournaments \cite[\S2, Problems~5--7]{Cherlin}.

We prove that every one of these generic oriented graphs has the
finite submodel property. Varying the forbidden tournaments gives
$2^{\aleph_0}$ distinct complete theories in the language of one binary
relation (Corollary~\ref{cor:continuum}). This answers Problem~7
and hence Problems~6 and~5, giving an affirmative answer to
Problem~1 in the finite-language setting.

Latka \cite{Latka} solved Cherlin's Problem~4 by classifying the
finite tournaments $T$ for which the finite tournaments omitting
$T$ are well-quasi-ordered by embeddability. Consider the countably
infinite homogeneous oriented graphs that omit $T$ and are
pseudofinite. We show that up to isomorphism there are at most
countably many such graphs when this order is a well-quasi-order
and $2^{\aleph_0}$ otherwise (Proposition~\ref{prop:fixed-tournament}
and the discussion following it).

For undirected graphs the analogous question concerns Henson's
graphs $H_t$ \cite[\S2, Problem~8]{Cherlin}. Write $K_t$ for the
complete graph on $t$ vertices. For $t\ge3$, $H_t$ is characterized
among countable $K_t$-free
graphs by its one-point extensions. If $U,V$
are disjoint finite vertex sets and $U$ contains no $K_{t-1}$, there is
a vertex outside $U\cup V$ adjacent to every vertex of $U$ and to no
vertex of $V$ \cite[Lemma 2.1 and Theorem 2.3]{HensonGraphs}. For $t=3$,
Cherlin's Problem~9 asks whether for each $k$ there are arbitrarily
large finite triangle-free graphs satisfying this condition whenever
$|U|+|V|\le k$. Carter's construction gives such graphs for every
$t\ge3$ with $K_t$ forbidden \cite[Theorems 1.1--1.2]{Carter}.
Hence each $H_t$ is pseudofinite (Proposition~\ref{prop:graph-translation}).

Both Henson graphs and generic oriented graphs omitting tournaments
arise from hereditary classes with free amalgamation.
Two members of the same class can be joined over a common substructure
by taking their union and adding no edges between the two complements.
Theorem~\ref{thm:main} gives pseudofiniteness for the limit of every
such class in a finite relational language. In both graph applications
the language is binary, so Theorem~\ref{thm:in-age} gives finite
models in the age itself.

We first state the two main results and illustrate the construction
on the Henson graphs. Sections~\ref{sec:diagrams} and~\ref{sec:section}
develop the finite construction for relational structures.
Section~\ref{sec:transfer} gives the model-theoretic argument, and
Section~\ref{sec:cherlin} treats Cherlin's questions.
Appendix~\ref{app:precedents} compares the proof with earlier work.

Section~\ref{sec:order} considers a consequence of the
pseudofiniteness of $H_3$. By a theorem of Shelah, its theory has
$\mathrm{SOP}_3$ \cite[Claim 2.8(2)]{Shelah}. We ask whether
$\mathrm{NSOP}_4$ holds for every pseudofinite $\aleph_0$-categorical
theory in a countable language.

\begin{definition}[Hereditary classes and free amalgamation]\label{def:free}
Let $L$ be a finite relational language. We fix the truth value of
each relation symbol of arity zero. We write $A\subseteq M$ if $A$
is an $L$-substructure of $M$, and $A\subseteq_\omega M$ if, in
addition, $A$ is finite. Since $L$ is relational, we identify each
subset of $M$ with the unique substructure of $M$ on that set. Thus
$R^A=R^M\cap A^r$ for each $r$-ary $R\in L$. For $A\subseteq M$
and $a\in M$, write $Aa$ for $A\cup\{a\}$.

An \emph{$L$-embedding} is an isomorphism onto a substructure.
Write $\operatorname{Emb}_L(A,M)$ for the set of $L$-embeddings
of $A$ into $M$. The \emph{age} of $M$ consists of the finite
$L$-structures that embed in $M$.

Let $\cK$ be a class of finite $L$-structures closed under isomorphism.
We say that $\cK$ is \emph{hereditary} if $A\subseteq B\in\cK$
implies $A\in\cK$. Suppose $B_1,B_2\in\cK$ and $A=B_1\cap B_2$
is a common substructure. Their \emph{free amalgam} $B_1\oplus_A B_2$
has universe $B_1\cup B_2$ and
\[
              R^{B_1\oplus_A B_2}=R^{B_1}\cup R^{B_2}
              \qquad (R\in L).
\]
We say that $\cK$ \emph{has free amalgamation} if $B_1\oplus_A B_2$
belongs to $\cK$ for every such $A,B_1,B_2$, including $A=\varnothing$.
By a \emph{free amalgamation class} we mean a hereditary class with
free amalgamation. We assume throughout that such classes have
arbitrarily large members.

An $L$-structure $M$ is \emph{homogeneous} if every isomorphism
between finite substructures of $M$ extends to an automorphism of
$M$. The \emph{Fra\"iss\'e limit} of $\cK$, denoted by $M_{\cK}$,
is the unique countable homogeneous structure of age $\cK$, up to
isomorphism.
\end{definition}

Free amalgamation over the empty structure gives joint embedding.
We recall the proof of existence and uniqueness of $M_{\cK}$ in
Lemma~\ref{lem:generic}. Siniora and Solecki call $M_{\cK}$ a
\emph{free homogeneous structure} \cite[Definitions 4.1--4.2]{SinioraSolecki}.

\begin{definition}\label{def:finite}
An infinite $L$-structure $M$ is \emph{pseudofinite} if every
$\sigma\in\operatorname{Th}(M)$ has a finite $L$-model. It has the
\emph{finite submodel property} if for every such $\sigma$ there is
some $A\subseteq_\omega M$ with $A\models\sigma$
\cite[\S11]{CherlinRevisited}. The property holds \emph{over finite
parameters} if every expansion $(M,\bar a)$ by a finite tuple from
$M$ has the finite submodel property. Equivalently, for each $L$-formula
$\varphi(\bar x)$ and each $\bar a\in M^n$, where $n=|\bar x|$,
\[
  M\models\varphi(\bar a)
  \quad\Longrightarrow\quad
  \exists A\subseteq_\omega M\;
  \bigl(\bar a\in A^n\ \land\ A\models\varphi(\bar a)\bigr).
\]
\end{definition}

\begin{definition}\label{def:extension}
Let $\cK$ be a hereditary class of finite $L$-structures.
An $L$-structure $B$ is a \emph{one-point extension} of $A$ if
$A\subseteq B$ and $B=Ab$ for some $b\in B\setminus A$. For each
integer $k\ge0$ and $L$-structure $F$, we write
$F\models\mathrm{Ext}_k(\cK)$ if, for each one-point extension
$A\subseteq B$ in $\cK$ with $|A|\le k$, every $L$-embedding
$e:A\hookrightarrow F$ extends to an $L$-embedding
$\hat e:B\hookrightarrow F$.

A \emph{minimal obstruction} for $\cK$ is a finite $L$-structure
$Q\notin\cK$ such that $A\in\cK$ for every $A\subsetneq Q$.
We count minimal obstructions up to isomorphism.
\end{definition}

Every finite $L$-structure outside $\cK$ contains a minimal
obstruction. Since $L$ is finite, $\cK$ has only finitely many
minimal obstructions if and only if their cardinalities are bounded.
Indeed, on a fixed $n$-element set each relation of positive arity $r$
has $2^{n^r}$ possible interpretations. Thus for any $g$ there are only
finitely many $L$-structures of size at most $g$ up to isomorphism.
Conversely, any finite list of finite structures admits a common
bound on their sizes.

\begin{theorem}\label{thm:main}
Let $\cK$ be a hereditary class of finite structures with free
amalgamation in a finite relational language $L$. Then $M_{\cK}$
is pseudofinite.
\end{theorem}

We prove Theorem~\ref{thm:main} in Section~\ref{sec:transfer},
immediately after Proposition~\ref{prop:truncation}. For a sentence
of quantifier rank $d$ we need only a finite structure that agrees
with $M_{\cK}$ through rank $d$. We obtain one by forbidding just
the minimal obstructions of order at most $d$. This leaves unchanged
the one-point extensions over fewer than $d$ elements, but the
resulting finite structure may lie outside $\cK$.

When there are only finitely many minimal obstructions, we can
forbid them all at once. Theorem~\ref{thm:bounded} is the finite
construction that makes this possible. For binary languages a
second argument, Proposition~\ref{prop:binary}, gives the same
conclusion even with infinitely many minimal obstructions.

\begin{theorem}\label{thm:in-age}
Let $\cK$ be as in Theorem~\ref{thm:main}. Suppose that $\cK$ has
only finitely many minimal obstructions up to isomorphism or that
every relation symbol in $L$ has arity at most two. For every $k\ge0$
there is a finite $F\in\cK$ satisfying $\mathrm{Ext}_k(\cK)$.
\end{theorem}

The distinction between the two theorems is necessary.
Example~\ref{ex:unbounded} gives a ternary free amalgamation class
whose limit satisfies a sentence with no model in the class.
The following consequence of Theorem~\ref{thm:in-age} is proved
in Section~\ref{sec:transfer}.

\begin{corollary}\label{cor:parameters}
Under the hypotheses of Theorem~\ref{thm:in-age}, $M_{\cK}$ has
the finite submodel property over finite parameters.
\end{corollary}

We illustrate the proof of Theorem~\ref{thm:in-age} for the class
of finite $K_t$-free graphs. Here a homomorphism preserves every
clique, which is the only property of the maps we need.

\begin{definition}[Graphs and auxiliary digraphs]\label{def:digraph-notation}
A \emph{graph} is a structure with a single symmetric, irreflexive
relation $E$. Write $N(w)=\{x:E(w,x)\}$. In a digraph with arrow
relation $\to$, put
\[
                     N^+(w)=\{x:w\to x\}.
\]
A \emph{common predecessor} of $A$ is a vertex $w$ with
$A\subseteq N^+(w)$. The \emph{directed girth} is the length of a
shortest directed cycle, or infinity if there is none. An
\emph{oriented graph} is a digraph in which $\to$ is asymmetric.
When $\to$ is auxiliary to an $L$-structure $W$, the set $N^+(w)$
is computed in this digraph and carries its $L$-structure from $W$.
\end{definition}

\begin{corollary}[Henson graphs]\label{cor:henson}
For $t\ge3$ and integers $k,n\ge1$ there is a finite simple
$K_t$-free graph $F$ of order at least $n$ such that whenever
$U,V\subseteq F$ are disjoint, $|U|+|V|\le k$, and $U$ contains
no $K_{t-1}$, there exists $w\notin U\cup V$ adjacent to all of
$U$ and to none of $V$. Each $H_t$ has the finite submodel property
over finite parameters in the single graph relation.
\end{corollary}

\begin{proof}
Put $\ell=\max(2,k,n)$. By Proposition~\ref{prop:graph-section} there
is a finite simple graph $G$ with an orientation $\to$ having no
directed triangle and satisfying the following condition. For all disjoint sets
$U,V\subseteq G$ with $|U|+|V|\le\ell$, there is a vertex
$w\in G\setminus(U\cup V)$ with $U\subseteq N^+(w)$ and no
neighbor in $V$. Moreover, there is a graph homomorphism
$\pi:N^+(w)\to U$ whose restriction to $U$ is the identity.

Take the following substructure of $G$, computing $N^+(w)$ in the
given orientation of $G$.
\[
  F=\{w\in G : N^+(w)\text{ contains no }K_{t-1}\}.
\]
The orientation of a clique in $G$ is transitive, since
$x\to y\to z\to x$ is impossible. Hence every $K_t$ in $G$ contains
a vertex $w$ with all its other vertices in $N^+(w)$. It follows
that $F$ is $K_t$-free.

Now let $U,V\subseteq F$ satisfy the hypotheses of the corollary.
Choose $w$ and $\pi$ as above. A homomorphism into a loopless graph
is injective on each clique. A copy of $K_{t-1}$ in $N^+(w)$
would therefore give one in $U$. Thus $w\in F$.
Since $F\subseteq G$, $w$ is adjacent in $F$ to every member of $U$
and to none of $V$. The argument applies whenever $|U|+|V|\le\ell$.
Taking $U=\varnothing$ and extending independent sets of size at
most $\ell$ gives $|F|\ge\ell+1$. Finally, the finite $K_t$-free
graphs form a free amalgamation class in a binary language, so the
finite submodel property over finite parameters follows from
Corollary~\ref{cor:parameters}.
\end{proof}

Henson used the same criterion to define a subgraph in the countable case
\cite[\S2, Lemma 2.1]{HensonGraphs}. In his ordered presentation of the
countable universal graph, orient each edge towards its smaller endpoint.
Given finite disjoint $U,V$ with $U$ containing no $K_{t-1}$, he chooses
$w$ larger than every element of $U\cup V$ with $N^+(w)=U$. In the
finite proof, the homomorphism $\pi$ suffices. For example, when $t=3$
and $U$ is independent, an edge in $N^+(w)$ would map to an edge
in $U$. This proves that $N^+(w)$ is independent.

\begin{proposition}\label{prop:graph-translation}
For fixed $t\ge3$, pseudofiniteness of $H_t$ is equivalent to the
existence, for each $k$, of a finite simple $K_t$-free graph with
the extension property of Corollary~\ref{cor:henson} for
$|U|+|V|\le k$.
\end{proposition}
\begin{proof}
For $i+j\le k$ use tuples $\bar u,\bar v$ of lengths $i,j$.
Let $\delta$ say their entries are pairwise distinct, and let
$\eta(\bar u)$ say that no $t-1$ of the $u$'s form a clique. The
latter is a finite conjunction over the $(t-1)$-subsets of the
indices. The sentence for this pair of lengths is
\[
 \forall\bar u\,\forall\bar v\ \Bigl(\delta\land\eta(\bar u)
 \ \longrightarrow\ \exists w\,
 \bigl(w\notin\bar u\bar v\,\land\!
       \bigwedge_{a=1}^{i}E(w,u_a)\,\land\!
       \bigwedge_{b=1}^{j}\neg E(w,v_b)\bigr)\Bigr),
\]
where $w\notin\bar u\bar v$ abbreviates the inequalities to all
entries. Conjoin these finitely many sentences with the universal
axioms for simple $K_t$-free graphs. The conjunction holds in $H_t$,
so pseudofiniteness gives a finite graph with all the required
witnesses. Conversely, let $G$ be such a finite graph and let
$e:A\to A'$ be an isomorphism, where $A\subseteq H_t$,
$A'\subseteq G$, and $|A|<k$. For $x\in H_t\setminus A$, put
$U=e(A\cap N(x))$ and $V=A'\setminus U$. Then $U$ contains no
$K_{t-1}$, since $H_t$ omits $K_t$. The extension property of $G$
extends $e$ to $Ax$. The same argument in $H_t$ extends
$e^{-1}$ over any vertex of $G\setminus A'$. By induction on
formulas the two graphs agree through quantifier rank $k$
(Lemma~\ref{lem:rank}). Taking $k$ at least the rank of a given
sentence proves pseudofiniteness.
\end{proof}

\section{Finite diagrams and auxiliary orientations}\label{sec:diagrams}

We begin with the standard construction of the Fra\"iss\'e limit
by realizing one-point extensions. We then characterize the minimal
obstructions to free amalgamation and construct the auxiliary
orientation used in the proof of Corollary~\ref{cor:henson}.

\begin{lemma}\label{lem:generic}
For a free amalgamation class $\cK$ in a finite relational language,
there is a countably infinite structure of age $\cK$ satisfying
$\mathrm{Ext}_k(\cK)$ for every $k$. It is unique up to isomorphism,
is homogeneous, and its complete theory has a unique countable model.
\end{lemma}
\begin{proof}
Construct a chain $M_0\subseteq M_1\subseteq\cdots$ in $\cK$ with
$M_0=\varnothing$. For each $A\subseteq M_n$ there are only finitely
many one-point extensions $A\subset B\in\cK$ up to isomorphism over
$A$. Form $M_{n+1}$ by successively taking the free amalgam over $A$
with a copy of each such $B$, for all $A\subseteq M_n$. Every finite
subset of $M=\bigcup_n M_n$ lies in some $M_n$, so $M$ satisfies all
the extension axioms. Every member of $\cK$ embeds in $M$ by induction
on its size. Thus $M$ has age $\cK$ and is infinite. Conversely,
let $M'$ be a countable homogeneous structure with this age. Given
$A\subseteq_\omega M'$ and a one-point extension $A\subset B\in\cK$,
choose an embedding $e:B\to M'$. Homogeneity extends
$(e|_A)^{-1}:e(A)\to A$ to an automorphism of $M'$, yielding an
embedding of $B$ into $M'$ over $A$.

Between two such countable structures, a finite partial isomorphism
extends by one point on either side by the extension property.
Alternating sides according to enumerations gives an isomorphism.
Applying this to two copies of the same structure gives homogeneity.
The exclusion of each forbidden diagram and each one-point extension
axiom is first order, since a finite diagram names every atomic
relation and its truth value on the tuple, including equality.
Each countable model of the complete theory thus has its age
contained in $\cK$ and satisfies all extension axioms. The same
argument gives uniqueness.
\end{proof}

\begin{definition}\label{def:irreducible}
The \emph{Gaifman graph} of an $L$-structure $A$ joins distinct
vertices $x,y$ if, for some $R\in L$, a tuple in $R^A$ contains
both $x$ and $y$. A finite structure is \emph{irreducible} if its
Gaifman graph is complete. In particular, for $C\subseteq A$ to be
irreducible, any two distinct elements of $C$ must occur together
in a relation tuple all of whose entries lie in $C$.
\end{definition}

\begin{lemma}[Folklore {\cite[Lemma 4.5]{SinioraSolecki}}]
\label{lem:obstruction}
A hereditary class containing the empty structure is closed under
free amalgamation if and only if each of its minimal obstructions
is irreducible.
\end{lemma}
\begin{proof}
If two distinct vertices $u,v$ of a minimal obstruction $C$ never
occur together in a relation tuple, put $A=C\setminus\{u,v\}$.
Then $C=Au\oplus_A Av$, and both $Au$ and $Av$ belong to the
class. Conversely, every finite structure outside a hereditary class
contains a minimal obstruction. An irreducible substructure
in a free amalgam lies on one side, since a tuple cannot meet both
sides outside the base. An amalgam of two members therefore omits
every irreducible minimal obstruction.
\end{proof}

Siniora and Solecki record this characterization as folklore learned
from Dugald Macpherson.

\begin{lemma}\label{lem:types}
For $k\ge2$ and $g\ge3$ there is a finite directed graph $D$ with
no directed cycle of length at most $g$ in which every set of at
most $k$ vertices has a common predecessor.
\end{lemma}
\begin{proof}
Take a full ordered $k$-ary tree of depth $g$ with $h$ vertices.
The vertices of $D$ are its colorings from $h+1$ colors with
no repetition on any root-to-leaf path. Put $s\to t$ when the
subtree below some child of the root of $s$ equals the truncation
of $t$ to depth $g-1$, as an ordered colored tree. Given $k$
colorings, place their truncations at the $k$ children of a new
root and use a color appearing nowhere below it. This gives a
common predecessor. Pad a shorter nonempty list by repetitions.
Any vertex suffices for the empty list.

Along a path $t_0\to\cdots\to t_j$, $1\le j\le g$, follow the
chosen child indices in the first tree. At depth $j$ the node has
the root color of $t_j$, by successive restriction of the tree
equalities. This color differs from the root color of $t_0$.
Thus $t_j\ne t_0$.
\end{proof}

Lemma~\ref{lem:types} also follows from
the directed graph construction of Anbalagan et al.\
\cite[Theorem 11]{Anbalagan}, with their parameters $g+1$ and $k$.
The tree proof is a variant of L\'echine and Seiller's construction
\cite[\S5.2, Definition 5.3 and Lemma 3]{LechineSeiller}.
The common predecessor in Lemma~\ref{lem:types} determines the label
of a vertex realizing a given one-point extension. Directed girth
greater than $g$ ensures that every subdigraph on at most $g$
vertices is acyclic.

\begin{definition}[Words and tests]\label{def:tests}
In the next construction and in Section~\ref{sec:section}, a word $x$
is a finite sequence of symbols. Write $x(p)$ for its entry in
position $p$, also called cell $p$. The first entry is the
\emph{label} of $x$, a vertex of the digraph $D$ of
Lemma~\ref{lem:types}. A \emph{test} $(p,v)$ occupies two consecutive
cells of $x$ and accepts a word $y$ if $y(p)=v$. For $p=*$ it accepts
every word. A \emph{slot} is a list of tests and accepts $y$ if
every test in the list accepts $y$.

The first test in a slot of $x$ is either $(1,t)$, where
$x(1)\to t$ in $D$, or $(1,\bot)$, where $\bot$ is a symbol outside
$D$. The latter test \emph{disables} the slot. Write $x\to_i y$ if
slot $i$ of $x$ accepts $y$, and $x\to y$ if $x\to_i y$ for some
$i$. In this case we call $y$ a \emph{target} of $x$.
To \emph{copy} position $p$ of a word $a$ in a slot is to include
the test $(p,a(p))$ in that slot.
\end{definition}

\begin{proposition}\label{prop:graph-section}
For $k\ge2$ and $g\ge3$ there is a finite oriented graph of directed
girth greater than $g$ with the following property. In its underlying
simple graph $G$, for all disjoint $U,V$ with $|U|+|V|\le k$ there
are a vertex $w\notin U\cup V$ and a graph homomorphism
$\pi:N^+(w)\to U$ such that $U\subseteq N^+(w)$,
$\pi|_U=\mathrm{id}_U$, and $w$ is nonadjacent to every vertex of $V$.
\end{proposition}
\begin{proof}
Choose $D$ as in Lemma~\ref{lem:types} and put $N=2+k+3k^2$.
Take all words of length $1+2kN$ consisting of a label followed by
$k$ slots of $N$ tests each. The alphabet is the disjoint union of
the vertices of $D$, the cell positions, and the symbols $*,\bot$.
After the first test in each slot, the remaining tests may use any
position or $*$ and any value from the alphabet. Arrows
project to $D$, so a short directed cycle would give a short closed
walk, and hence a short directed cycle, in $D$. In particular the
orientation has neither loops nor opposite arrows.

List $U=\{a_1,\ldots,a_m\}$. For the label of $w$ choose a common
predecessor of the labels of all vertices in $U\cup V$. As $D$ has
neither loops nor opposite arrows, $w\notin U\cup V$ and no vertex
of $U\cup V$ points to $w$. Enable just $m$
slots. In slot $i$ require the label of $a_i$ and, for each other
parameter, require the value of $a_i$ at some cell where it differs
from that parameter. For two members of $U$ use the same separating
cell in their two slots. The slots are then mutually exclusive and
none accepts a member of $V$.

It remains to arrange that each arrow between their targets maps to
an arrow between the parameters. If $i\ne j$ and $a_i$ does not
point to $a_j$, choose in each slot of $a_i$ one failed test on
$a_j$. A failed test has an actual cell position, including the
first test $(1,\bot)$ of a disabled slot. Suppose the chosen test
occupies cells $d,d+1$ and reads $(p,v)$.
In slot $i$ of $w$ require the values $p,v$ at cells $d,d+1$.
In slot $j$ require the value $a_j(p)$ at cell $p$. This actual
value differs from $v$, so the chosen test fails on any pair
of words accepted by these two slots. Each slot uses at most
$k$ initial and separating tests, at
most $2k(k-1)$ tests copying the contents of failed tests, and at
most $k(k-1)$ tests copying the values they inspected. Pad with
unconditional tests. Every requirement in slot $i$ holds on $a_i$.

Define $\pi(y)=a_i$ when slot $i$ of $w$ accepts $y$. The slots
are disjoint and slot $i$ accepts $a_i$, so $\pi|_U=\mathrm{id}_U$.
Vertices accepted by one slot have the same label and hence are
nonadjacent. If $y\to y'$ and $\pi(y)=a_i\ne a_j=\pi(y')$, the
preceding construction excludes $a_i\not\to a_j$. Thus $\pi$
preserves edges of $G$. For $U=\varnothing$, all slots are disabled
and $N^+(w)=\varnothing$.
\end{proof}

\section{The finite extension theorem}\label{sec:section}

Fix a free amalgamation class $\cK$ in a finite relational language
$L$. Suppose that $\cK$ has only finitely many minimal obstructions.
For each $k$ we seek a finite $F\in\cK$ satisfying
$\mathrm{Ext}_k(\cK)$. As in the proof of Corollary~\ref{cor:henson},
we first construct a finite structure $W$ with an auxiliary digraph.
We then take as $F$ the set of all $v\in W$ for which
$\{v\}\cup N^+(v)$ belongs to $\cK$.

Two properties of $W$ suffice. Each copy $Q$ of a minimal obstruction
must lie in $\{v\}\cup N^+(v)$ for some $v\in Q$. Moreover, for
$A\subseteq W$ of size at most $k$ and each one-point extension
$Ab\in\cK$ of $A$, we need a realization $w$ of this extension
over $A$ such that $\{w\}\cup N^+(w)$ contains no minimal obstruction.
For this we construct a map onto $Ab$ fixing $A$ whose restriction
to every irreducible substructure is an embedding.

\subsection{Selecting a substructure}

\begin{definition}\label{def:fixed-section}
The \emph{support} of a tuple is the set of its entries. A
\emph{color} is the isomorphism type of a one-element member of
$\cK$. It specifies the truth of every atomic formula in one variable.

Let $W$ be a finite $L$-structure with an auxiliary directed graph
$\to$ on its universe. For $w\in W$ put
\[
                 C_w=\{w\}\cup N^+(w)\subseteq W .
\]
Let $A\subseteq W$ and let $B=Ab$ be a one-point extension of $A$.
A \emph{section over $A$ for $B$} consists of $w\in W\setminus A$
and a map $\pi:C_w\to B$ satisfying the following conditions.
\begin{enumerate}
\item $A\subseteq N^+(w)$, $\pi|_A=\mathrm{id}_A$, and $\pi(w)=b$.
\item $\pi|_{Aw}:Aw\to B$ is an isomorphism.
\item For every irreducible $C\subseteq C_w$, the restriction
      $\pi|_C:C\to B$ is an embedding.
\end{enumerate}
\end{definition}

The map $\pi$ is a \emph{homomorphism-embedding} in the sense of
Hubi\v{c}ka and Ne\v{s}et\v{r}il \cite[Definition 2.3]{HubickaNesetril}.
Indeed, the support of every tuple in a relation is irreducible,
so $\pi$ preserves the relation. The embedding
of $B$ that fixes $A$ and sends $b$ to $w$ is a right inverse to $\pi$.

For simple graphs every homomorphism embeds each clique. In a
$3$-uniform hypergraph on four vertices with three triples, the
identity map to the complete hypergraph preserves all three triples
but fails to reflect the fourth \cite[Example 4.7]{SinioraSolecki}.
These four vertices form an irreducible structure. If they occur
in $C_w$, condition~(3) of Definition~\ref{def:fixed-section}
requires their images to span exactly three triples.

\begin{proposition}\label{prop:sections-delete}
Let $g$ bound the sizes of the minimal obstructions for $\cK$.
Let $W$ be a finite $L$-structure with an auxiliary digraph on its
universe. Suppose every one-element substructure of $W$ belongs to $\cK$.
Assume the following.
\begin{enumerate}
\item Its auxiliary graph has directed girth greater than $g$.
For every $R\in L$ and $\bar y\in R^W$ with support $S$ of size at least two,
some $x\in S$ points to every vertex of $S\setminus\{x\}$.
\item For each $A\subseteq W$ of size at most $k$ and each one-point
extension $B\in\cK$ of $A$,
there is a section over $A$ for $B$.
\end{enumerate}
Put
\[
                  F=\{v\in W:C_v\in\cK\}.
\]
Then $F\in\mathcal K$ and $F\models\mathrm{Ext}_k(\mathcal K)$.
\end{proposition}

\begin{proof}
Let $C\subseteq W$ be a minimal obstruction for $\cK$.
It has at least two vertices and is irreducible. The restriction of
$\to$ to $C$ is acyclic. Choose a vertex $v$ of indegree zero in
$C$. For each $y\in C\setminus\{v\}$ there are $R\in L$ and a tuple
in $R^C$ containing both $v$ and $y$. The vertex furnished by (1)
for that tuple must be $v$, since any other would point to $v$.
Consequently $v$ points to every other vertex of $C$.

For this $v$ we have $C\subseteq C_v$, so $C_v\notin\mathcal K$ and
$v\notin F$. Hence $F$ omits every minimal obstruction and belongs
to $\mathcal K$.

Identify a structure $A$ of size at most $k$ with its image under
an embedding into $F$, and let $B\in\mathcal K$ be a one-point
extension over this image. By (2) there is a section
$(w,\pi)$ in $W$. If $C_w\notin\mathcal K$, it contains a minimal
obstruction $Q$. Since $Q$ is irreducible, $\pi|_Q$ would embed $Q$
in $B$, contrary to $B\in\mathcal K$. Thus $C_w\in\mathcal K$,
so $w\in F$. Since $Aw\subseteq F\subseteq W$, the inverse of
$\pi|_{Aw}$ embeds $B$ into $F$ over $A$.
\end{proof}

\subsection{The construction and the finite extension theorem}

The construction of $W$ uses $L$, the one-element members of
$\mathcal K$, and the integers $k,g$. We take inspiration from
Carter's proof for graphs \cite[Sections 2.2--2.4]{Carter},
in particular his use of tests on the entries of a word.
For each relation symbol we record the truth value on each ordered
tuple of indices. The additional comparisons defined below ensure
that $\pi$ reflects as well as preserves the relation on each
irreducible substructure.

\begin{definition}\label{def:words}
Fix $k\ge2$ and $g\ge3$, and choose the finite digraph $D$ of
Lemma~\ref{lem:types}. For $[h]=\{1,\ldots,h\}$ put
\[
   H=2k(k+1)\binom{k}{2},
   \qquad N=4+(k-1)+3k(k-1)+(k+2)H.
\]
A word $x$ has $3+2kN$ cells. The first three record its label in
$D$, its color, and its table as defined below. The remaining cells
form $k$ slots of $N$ tests each, as in Definition~\ref{def:tests}.
We impose the additional requirement that any two enabled slots of
$x$ demand different values at some common cell position. Thus
$x\to_i y$ holds for at most one $i$ for each ordered pair $(x,y)$.

The table of $x$ contains the following finite data.
\begin{enumerate}
\item For each $r$-ary $R\in L$ and each $\sigma\in\{0,\ldots,k\}^r$
containing both $0$ and a nonzero entry there is a bit $e_R(\sigma)$.
\item Each pair of slots $i<j$ has one instruction concerning their
respective targets $u,v$. A \emph{directed instruction} specifies
a direction and an index $z\in[k]$ and requires the corresponding
arrow $u\to_z v$ or $v\to_z u$. An \emph{absence instruction}
specifies, for each $z\in[k]$, two indices in $[N]$. The first
selects a test in slot $z$ of $u$ to be evaluated on $v$, and the
second selects a test in slot $z$ of $v$ to be evaluated on $u$.
The instruction holds exactly when all $2k$ selected tests fail.
\end{enumerate}
The table uses only bits and indices and occupies a single cell.
Take disjoint finite alphabets for the labels, colors, tables, cell
positions, and special symbols. A demanded value $v$ may be any
member of their union. In particular a test may inspect either cell
of another test, even one that contains a position. This defines
the finite set of all words satisfying the slot rules.
\end{definition}

\begin{definition}\label{def:word-relations}
Let $W$ have the set of words as its universe. Give each relation
symbol of arity zero its truth value in $\mathcal K$ and each
one-element substructure the diagram specified by its color.
For a tuple $\bar y$ with support $S$ of size at least two,
$R(\bar y)$ is false unless some $x\in S$ points to all other
members of $S$ in distinct slots. We call such an $x$ a
\emph{source} of the tuple. For such $x$, let $\sigma$
replace each occurrence of $x$ in $\bar y$ by $0$ and each other
entry by its slot in $x$. The relation holds if and only if
$e_R(\sigma)=1$ in the table of $x$ and, for each pair of slots
used in $\sigma$, the corresponding targets satisfy the instruction
for that pair.
\end{definition}

The arrows on words project to the arrows of $D$. A directed cycle
of length at most $g$ on words would give a closed walk of that
length in $D$, hence also a directed cycle of length at most $g$
there. In particular the vertex $x$ in
Definition~\ref{def:word-relations} is unique when it exists.

\begin{lemma}\label{lem:section}
For every $k\ge2$ and $g\ge3$, the finite structure $W$ of
Definition~\ref{def:word-relations} has an auxiliary digraph of
directed girth greater than $g$. For each $R\in L$, every tuple
in $R^W$ with at least two distinct entries has a source pointing
to every other vertex in its support.
Suppose $A=\{a_1,\ldots,a_m\}\subseteq W$, where the $a_i$ are
distinct and $m\le k$. For every one-point extension $B=Ab$ with
$\{b\}\in\cK$, there is a section $(w,\pi)$ over $A$ for $B$ with
$w\to_i a_i$ for $1\le i\le m$. In particular, $\pi$ fixes $A$,
maps $Aw$ isomorphically onto $B$, and embeds each irreducible
substructure of $C_w$ into $B$.
\end{lemma}

We apply the lemma first. Section~\ref{subsec:sections-proof} proves
Lemma~\ref{lem:section}, including the assertion that $\pi$ reflects
relations on each irreducible substructure.

\begin{theorem}[Finite extension theorem]\label{thm:bounded}
Let $\cK$ be a hereditary class of finite $L$-structures with free
amalgamation, where $L$ is a finite relational language. Suppose
$\cK$ has only finitely many minimal obstructions up to isomorphism.
For every $k\ge0$ there exists a finite $F\in\cK$ such
that for every one-point extension $A\subseteq B$ in $\cK$ with
$|A|\le k$ the restriction map
\[
     \operatorname{Emb}_L(B,F)\longrightarrow \operatorname{Emb}_L(A,F),
     \qquad h\longmapsto h|_A ,
\]
is surjective. Equivalently, $F\models\mathrm{Ext}_k(\cK)$.
\end{theorem}

\begin{proof}
Choose $g\ge3$ with $|Q|\le g$ for each of the finitely many minimal
obstructions $Q$. Take $W$ from Lemma~\ref{lem:section} with
parameters $\max(2,k)$ and $g$, and put
\[
                F=\{v\in W:C_v\in\cK\}.
\]
Every singleton of $W$ belongs to $\cK$. By the directed girth and
the condition on relation tuples, every copy of a minimal
obstruction contains a vertex $v$ for which the whole copy lies in
$C_v$ (Proposition~\ref{prop:sections-delete}). Thus $F\in\cK$.

Fix an embedding $e:A\hookrightarrow F$ and a one-point extension
$B=Ab$ as in the statement. Identify $A$ with $e(A)$.
Lemma~\ref{lem:section} gives a section $(w,\pi)$ over $A$ for $B$.
If $C_w$ contained a minimal obstruction $Q$, then
$\pi|_Q$ would embed $Q$ into $B$, since $Q$ is irreducible.
Thus $w\in F$. Sending $b$ to $w$ extends $e$ to an
embedding of $B$ into $F$. The definition of $F$ depends only on $W$
and $\cK$, so it works simultaneously for all $A,B$ and $e$.
\end{proof}

\subsection{Proof of the section lemma}\label{subsec:sections-proof}

\begin{proof}[Proof of Lemma~\ref{lem:section}]
For the label of $w$ choose a common predecessor in $D$ of the labels
of the $a_i$. If $m=0$, use any label. Give $w$ the color of $b$.
Set each bit on the indices $0,1,\ldots,m$ by evaluating the
corresponding tuple in $B$ with $0$ denoting $b$ and $i$ denoting
$a_i$. For $i<j\le m$, if $a_i\to_z a_j$ or $a_j\to_z a_i$,
choose the instruction with that direction and slot $z$.
Otherwise use an absence instruction. For each $z\in[k]$ it names
one test in slot $z$ of $a_i$ that fails on $a_j$ and one in slot
$z$ of $a_j$ that fails on $a_i$. Disabled slots have a failing
first test. Complete the
unused entries of the table arbitrarily. This fixes the table of $w$
before its slot tests are chosen.

We now specify the tests for the first $m$ slots of $w$. In slot $i$
we copy positions of $a_i$, so $a_i$ passes every test in that slot.
\begin{enumerate}
\item Copy the label, color, and table in each slot $i$, placing the
label test first. For each $\{i,j\}\subseteq[m]$ choose a position at
which $a_i$ and $a_j$ differ and copy it in both slots.
\item If $i\ne j$ and slot $z$ of $a_i$ fails on $a_j$, choose one
of its failed tests $(p,v)$, occupying cells $d,d+1$ of $a_i$.
Copy positions $d,d+1$ in slot $i$ and position $p$ in slot $j$.
Here $p$ is an actual position and $a_j(p)\ne v$.
\item Let $P$ be the set of pairs (slot index, test index) named
by an absence instruction in any table of $w,a_1,\ldots,a_m$.
In every slot $i$ copy the two cells of $a_i$ at each such test.
Collect all actual positions inspected by any of these tests in
any of $a_1,\ldots,a_m$. Copy every collected position in each
slot $i$.
\end{enumerate}
Step (1) uses at most $3+(k-1)$ tests per slot. Step (2) uses at
most $2k(k-1)$ for failed tests in the word being copied and
$k(k-1)$ for failures on that word. There are at most $k+1$ tables,
each naming at most $2k\binom{k}{2}$ tests. Thus $|P|\le H$.
Step (3) uses at most $2H+kH$ tests per slot, independently of
the indices named in the tables. The prescribed $N$ suffices.
Pad the slots with unconditional tests and disable the unused slots.
The separating positions in (1) give the required disjointness of
enabled slots. We have obtained a word $w$ with $w\to_i a_i$ for
each $i$. Its label guarantees $w\notin A$. By the choice of the
table, the map fixing $A$ and sending $w$ to $b$ is an isomorphism
from $Aw$ onto $B$. This includes tuples with repeated entries,
since the bits were indexed by ordered lists.

For the irreducibility assertion put $\pi(w)=b$ and $\pi(y)=a_i$
for $w\to_i y$. We first record two consequences for targets
$y,y'$ of $w$, with $\pi(y)=a_i$ and $\pi(y')=a_j$.
\begin{enumerate}
\item[(a)] If $y\to_z y'$, then $a_i\to_z a_j$. The labels of $y,y'$
must differ, so $i\ne j$. If slot $z$ of $a_i$ rejected $a_j$, the
test chosen in (2) would also force slot $z$ of $y$ to reject $y'$.
\item[(b)] Each designated test in $P$ has the same outcome on
the ordered pair $(y,y')$ as on $(a_i,a_j)$. Its two cells agree
by (3). If the position in its first cell is actual, the inspected
cell also agrees by the last copying requirement in (3).
\end{enumerate}

Consider a tuple $\bar y\in R^{C_w}$ whose support has size at
least two. Its support maps
injectively under $\pi$. Indeed, if its source is $w$, distinct
targets lie in distinct slots of $w$. Otherwise its source is some
$y\in N^+(w)$ and every entry belongs to $N^+(w)$, since $y$
cannot point to $w$. By (a) the arrows from $y$ retain their distinct
slots at $\pi(y)$. Two different slots cannot accept the same word,
and none accepts its own source.

On every pair of targets of $w$ in this support, the presence or
absence of an auxiliary arrow, its direction, and its slot agree
with their values on the images. For a pair containing the source
this follows from (a), asymmetry and uniqueness of the slot. For
any other pair of targets the source's instruction was satisfied.
A directed instruction gives a labeled arrow which is preserved by (a).
An absence instruction supplies a failure in every slot in both
directions, and all these failures still hold on the images by (b).
Here the source's table is that of $w$ or a copy of some $a_i$'s
table, so all the designated tests belong to $P$.

Let $C\subseteq C_w$ be irreducible. Every pair of distinct
elements of $C$ occurs in a tuple
of a relation of $C$. The preceding two paragraphs therefore give
injectivity on $C$ and agreement of all labeled arrows on
$C\cap N^+(w)$ with those on its image. It remains to show, for
each $r$-ary $R\in L$ and $\bar y\in C^r$, that
\[
                \bar y\in R^W \quad\Longleftrightarrow\quad
                \pi\bar y\in R^B .
\]
For tuples with at least two distinct entries there are two cases.
If $w$ is not an entry, then $\pi\bar y$ lies in $A$. The labeled
arrows determine whether the tuple has a source pointing to its other
entries in distinct slots. When such a source exists, its image has
the same table by (1). Each directed instruction has the same truth
value on both tuples. By (b) this also holds for each designated
test in an absence instruction, including any test whose success
makes the instruction false. Definition~\ref{def:word-relations}
therefore gives the same value for $R$ on both tuples.

If $w$ is an entry, then $w$ points to every other vertex of the
tuple. These vertices occupy distinct slots of $w$ by injectivity
of $\pi|_C$. The bit in the table of $w$ is the value of $R$ on
$\pi\bar y$ in $B$. Every instruction between the slots holds on
the corresponding pair in $A$ by construction, hence on the pair
in $C$ by agreement of labeled arrows and (b). This proves the
equivalence in the second case. On tuples with one distinct entry
the equivalence follows from the colors, and relations of arity
zero have their fixed truth values. Thus $\pi|_C$ is an embedding.
\end{proof}

\section{Finite models at each quantifier rank}\label{sec:transfer}

Fix a hereditary class $\cK$ of finite $L$-structures with free
amalgamation. We now allow $\cK$ to have infinitely many minimal
obstructions. We prove Theorem~\ref{thm:main} by retaining finitely
many obstructions for each quantifier rank. We then show how the
binary hypothesis in Theorem~\ref{thm:in-age} allows us to take the
finite models in $\cK$ itself.

\subsection{One-point extensions and quantifier rank}

\begin{definition}[Agreement through rank $d$]\label{def:rank}
The \emph{quantifier rank} of a formula is the greatest nesting depth
of its quantifiers. Write $F\equiv_d M$ if $F$ and $M$ agree on
every $L$-sentence of quantifier rank at most $d$.
\end{definition}

\begin{lemma}\label{lem:rank}
Let $M=M_{\cK}$ and let $d\ge1$. Suppose that a finite structure
$F$ satisfies the following two conditions.
\begin{enumerate}
\item If $A\subseteq F$ and $|A|\le d$, then $A\in\cK$.
\item $F\models\mathrm{Ext}_{d-1}(\cK)$.
\end{enumerate}
Let $p:X\to Y$ be an isomorphism, where $X\subseteq F$, $Y\subseteq M$,
and $|X|=s\le d$. For each tuple $\bar a$ from $X$ and each
$L$-formula $\varphi(\bar x)$ of quantifier rank at most $d-s$,
\[
         F\models\varphi(\bar a)
         \quad\Longleftrightarrow\quad M\models\varphi(p\bar a).
\]
In particular, $F\equiv_d M$.
\end{lemma}

\begin{proof}
Suppose $s<d$. For each $a\in F\setminus X$,
$Xa$ belongs to $\cK$ by (1), so the extension
property of $M$ extends $p$ to an embedding of $Xa$
into $M$. For $b\in M\setminus Y$, condition~(2) extends $p^{-1}$
to an embedding of $Yb$ into $F$. For elements already
in $X$ or $Y$, use $p$ itself. Atomic formulas are preserved under
$p$, and preservation commutes with Boolean connectives. For
$\exists x\,\varphi$, extend $p$ to include a witness on either
side. The extended map has size at most $s+1$, and $\varphi$ has
rank at most $d-s-1$. Induction on formulas gives the assertion.
For sentences take $p=\varnothing$.
\end{proof}

\subsection{Omitting the obstructions of order at most \texorpdfstring{$d$}{d}}

\begin{definition}[The class $\mathcal D_d$]\label{def:truncation}
For $d\ge1$ let $\mathcal O_{\le d}$ consist of one representative
of each isomorphism type of minimal obstruction for $\cK$ of size
at most $d$. Let $\mathcal D_d$ be the class of finite $L$-structures
into which no member of $\mathcal O_{\le d}$ embeds.
\end{definition}

\begin{proposition}[Approximation by finitely many obstructions]\label{prop:truncation}
Let $\cK$ be a hereditary class of finite structures with free
amalgamation in a finite relational language $L$. For each $d\ge1$
there is a finite $F_d\in\mathcal D_d$ such that $F_d\equiv_d M_{\cK}$.
\end{proposition}
\begin{proof}
For every finite $L$-structure $X$,
\[
   X\in\mathcal D_d \quad\Longleftrightarrow\quad
   Y\in\cK\ \text{for every }Y\subseteq X\text{ with }|Y|\le d .
\]
Indeed, if $Y\subseteq X$ has size at most $d$ and $Y\notin\cK$,
then some member of $\mathcal O_{\le d}$ embeds in $Y$. Conversely,
the image of any embedding of a member of $\mathcal O_{\le d}$
into $X$ is such a $Y$. In particular $\cK\subseteq\mathcal D_d$.

Up to isomorphism, the minimal obstructions for $\mathcal D_d$ are
exactly the members of $\mathcal O_{\le d}$. Each retained obstruction lies
outside $\mathcal D_d$ and all its proper substructures lie
in $\cK$. Conversely, each minimal nonmember of $\mathcal D_d$
contains a member of $\mathcal O_{\le d}$ and must equal that copy.
The set $\mathcal O_{\le d}$ is finite since $L$ is finite. Its
members are irreducible by Lemma~\ref{lem:obstruction} applied to
$\cK$. The class $\mathcal D_d$ is hereditary and contains $\cK$,
so it has arbitrarily large members. Applying the converse direction
of the lemma to $\mathcal D_d$ gives free amalgamation.

We can now apply Theorem~\ref{thm:bounded} to $\mathcal D_d$ with
$k=d-1$. It gives a finite $F_d\in\mathcal D_d$ satisfying
$\mathrm{Ext}_{d-1}(\mathcal D_d)$. By the displayed equivalence,
each substructure of $F_d$ of size at most $d$ belongs to
$\cK$. Moreover, every one-point extension in $\cK$ over fewer
than $d$ elements belongs to $\mathcal D_d$, so
$F_d\models\mathrm{Ext}_{d-1}(\cK)$. Lemma~\ref{lem:rank} now
gives $F_d\equiv_d M_{\cK}$.
\end{proof}

\begin{proof}[Proof of Theorem~\ref{thm:main}]
If $M_{\cK}\models\sigma$, take $d\ge1$ at least the quantifier
rank of $\sigma$. Proposition~\ref{prop:truncation} gives a finite
$F_d\equiv_d M_{\cK}$, so $F_d\models\sigma$.
\end{proof}

The classes $\mathcal D_d$ decrease with $d$, and their intersection
is $\cK$. For example, take $\cK$ to be the triangle-free graphs.
Then $\mathcal D_2$ consists of all finite simple graphs. The disjoint
union of two triangles belongs to $\mathcal D_2$ and satisfies
$\mathrm{Ext}_1(\mathcal D_2)$, since each vertex has both a neighbor
and a distinct nonneighbor. It therefore agrees with $H_3$ through
rank two. For $H_3$ one can also choose finite models in the age at
every rank (Corollary~\ref{cor:henson}). Example~\ref{ex:unbounded}
gives a class for which this stronger conclusion fails.

\subsection{Finite models in the age}

\begin{definition}[The class $\mathcal E_q$]\label{def:binary-class}
For $q\ge2$ let $\mathcal E_q$ consist of those $A\in\cK$ whose
Gaifman graph has no clique of size $q+1$.
\end{definition}

\begin{proposition}\label{prop:binary}
If every relation symbol in $L$ has arity at most two, then for each $k$ there is a
finite $F\in\cK$ satisfying $\mathrm{Ext}_k(\cK)$, even when
$\cK$ has infinitely many minimal obstructions.
\end{proposition}
\begin{proof}
We use Herwig's argument for forbidden tournaments
\cite[proof of Theorem 4(a), p.~11]{Herwig} with binary
irreducibles in place of tournaments.
Put $q=\max(2,k+1)$. In a binary
language Gaifman adjacency of a pair is determined on that pair.
Thus every $(q+1)$-element subset of a larger clique is irreducible.
It follows that $\mathcal E_q$ is defined by omitting the members of
$\mathcal O_{\le q}$ and all irreducible structures of size $q+1$.
Indeed, every larger minimal obstruction for $\cK$ contains one of
the latter. Every minimal obstruction for $\mathcal E_q$ occurs on
this finite list of irreducible structures, so
Lemma~\ref{lem:obstruction} gives free amalgamation. Disjoint
unions of copies of any allowed singleton give arbitrarily large
members. The classes $\mathcal E_q$ and $\cK$ agree through size
$k+1$. By Theorem~\ref{thm:bounded}, choose $F\in\mathcal E_q$ with
$F\models\mathrm{Ext}_k(\mathcal E_q)$. Every extension $A\subset B\in\cK$
with $|A|\le k$ and $|B\setminus A|=1$ has $B\in\mathcal E_q$, so
$F\models\mathrm{Ext}_k(\cK)$.
\end{proof}

\begin{proof}[Proof of Theorem~\ref{thm:in-age}]
Theorem~\ref{thm:bounded} proves the assertion when there are
finitely many minimal obstructions. Proposition~\ref{prop:binary}
proves it when every relation symbol has arity at most two.
\end{proof}

\begin{proof}[Proof of Corollary~\ref{cor:parameters}]
Fix $A\subseteq_\omega M_{\cK}$ and a rank $r$. Take
$d=\max(1,|A|+r)$. By Theorem~\ref{thm:in-age} take a finite
$F\in\cK$ satisfying
$\mathrm{Ext}_d(\cK)$. Embed $A$ in $F$ by adding its elements
one at a time. Embed $F$ in $M_{\cK}$ over the identified copy of
$A$, again by adding one vertex at a time. Starting with the
identity on $A$, Lemma~\ref{lem:rank} gives agreement through
rank $r$ with constants naming $A$. The embedded copy of $F$
is the required finite substructure.
\end{proof}

\begin{example}\label{ex:unbounded}
In a ternary language the generic of a free amalgamation class can
fail the finite submodel property. Take finite $3$-uniform hypergraphs and
forbid as substructures all irreducible hypergraphs on more than three
vertices. This is a free amalgamation class by
Lemma~\ref{lem:obstruction}. This class contains the one-edge
hypergraph and independent sets of every finite size. Thus the
generic has at least four vertices, and its one-point extension
axioms give
\[
  \forall x\,\forall y\,(x\ne y\ \longrightarrow\ \exists z\,R(x,y,z)).
\]
A finite member of the age satisfying both requirements would itself
be an irreducible hypergraph on more than three vertices. Hence the
generic is pseudofinite by Theorem~\ref{thm:main} and fails the
finite submodel property. Here a pair adjacent in the Gaifman graph
can become nonadjacent on restriction to a subset, since the third
vertex of a hyperedge can lie outside that subset.
\end{example}

\begin{example}\label{ex:function}
The relational hypothesis is essential. All finite sets with one
total unary function $f$ freely amalgamate over subalgebras by taking
unions. To build their generic, take a chain of finite algebras. At
stage $n$, over every subalgebra of the current stage, realize every
extension of size at most $n$ by successive free unions. Each stage
is finite and the union realizes every finite extension over a
finite subalgebra. In particular each $x$ belongs to a finite
subalgebra. Extending it by two distinct new elements with image $x$
shows that the generic satisfies
\[
  \forall x\,\exists y\,\exists z\,
       (y\ne z\ \wedge\ f(y)=x\ \wedge\ f(z)=x).
\]
This sentence has no nonempty finite model, since the sizes of the
fibers sum to the size of the domain. If $f$ is represented by its
graph, free amalgamation over arbitrary substructures can
give one vertex two distinct images. For instance, take the
functions on $\{x,y\}$ and $\{x,z\}$ constant at $y$ and $z$,
respectively, where $x,y,z$ are distinct. The free union of their
graphs over $\{x\}$ contains both $(x,y)$ and $(x,z)$.
\end{example}

\section{Cherlin's questions on graphs and digraphs}\label{sec:cherlin}

Cherlin counts structures up to isomorphism and calls a structure
\emph{finitely homogeneous} if it is homogeneous in a finite relational
language. His \emph{finite model property} is what we call
pseudofiniteness. In these terms he makes Problem~1 precise and
proposes two successively more restrictive versions
\cite[\S2, Problems~5--7]{Cherlin}.
\begin{description}
\item[Problem 5.] Is there a finite language in which uncountably many
pairwise nonisomorphic $\aleph_0$-categorical structures are pseudofinite?
\item[Problem 6.] Are there $2^{\aleph_0}$ pairwise nonisomorphic
pseudofinite finitely homogeneous structures?
\item[Problem 7.] Are there $2^{\aleph_0}$ pairwise nonisomorphic
pseudofinite homogeneous directed graphs?
\end{description}

An affirmative answer to Problem~7 gives one to Problem~6. To see
why Problem~6 in turn implies Problem~5, note that there are only
countably many finite relational languages up to renaming. Thus
uncountably many examples must occur in a single language.
In that language there are only finitely many atomic diagrams of
$n$-tuples for each $n$. By homogeneity these diagrams determine
the automorphism orbits, so each structure is $\aleph_0$-categorical.
In fact our examples all have the same binary language and satisfy
the finite submodel property over finite parameters.

Within simple graphs each minimal obstruction for a free amalgamation
class is a clique, by Lemma~\ref{lem:obstruction}. Since cliques
are nested under embedding, the age is either unrestricted or the
age of all $K_t$-free graphs for a single $t\ge2$. The unrestricted
limit is the random graph, $t=2$ gives the edgeless graph, and
the remaining cases are the Henson graphs of
Corollary~\ref{cor:henson}. Thus the undirected graphs arising
from free amalgamation give only countably many examples.

Corollary~\ref{cor:henson} recovers Carter's answers to Cherlin's
Problems~8 and~9. For $t=3$ and $k=3$ the condition on the finite
graphs is the \emph{3-extension property} of the generic triangle-free
graph $H_3$. For all disjoint $U,V$ with $U$ independent and
$|U|+|V|\le3$, there must be a vertex outside $U\cup V$ adjacent
to every member of $U$ and to no member of $V$. This answers
Cherlin's Problem~3, which asks for arbitrarily large finite
triangle-free graphs with the condition stated for $|U|+|V|=3$
\cite[Introduction, Problem~3, and \S2]{Cherlin}. We require the
witness to lie outside $U\cup V$ throughout. With this convention,
on a graph with at least three vertices one can enlarge $V$ to
obtain the smaller cases.
Even-Zohar and Linial proved that Albert's construction gives
arbitrarily large examples \cite[\S3, Proposition~5 and
Corollary~6]{EvenZoharLinial}.

\subsection{Generic oriented graphs}

For oriented graphs the role of cliques is played by tournaments.
An infinite antichain of tournaments allows us to vary the forbidden
substructures independently.

\begin{definition}\label{def:digraph}
A \emph{tournament} is an oriented graph in which every
pair of distinct vertices supports an arrow. For a family
$\mathcal T$ of finite tournaments of order at least two, let
$\mathcal K_{\mathcal T}$ consist of the finite oriented graphs
omitting each member of $\mathcal T$ as a substructure,
and write $D_{\mathcal T}$ for its countable generic.
\end{definition}

\begin{theorem}\label{thm:digraph}
For every such $\mathcal T$, every $k$, and every $n$, there is a
member $F$ of $\mathcal K_{\mathcal T}$ of order at least $n$ such
that $F\models\mathrm{Ext}_k(\mathcal K_{\mathcal T})$.
The structure $D_{\mathcal T}$ has the finite submodel property
over finite parameters.
\end{theorem}
\begin{proof}
A tournament in a free amalgam lies on one side, since
there is no arrow between opposite sides outside the base. The age
is therefore a free amalgamation class, and it contains all finite
edgeless oriented graphs. Apply Proposition~\ref{prop:binary}
with $\max(k,n)$ in place of $k$. By induction on $i<n$, the
one-point extension of an edgeless $i$-vertex subgraph by an
isolated vertex embeds over that subgraph in $F$. Thus $|F|\ge n$.
The parameter conclusion follows from Corollary~\ref{cor:parameters}.
\end{proof}

To count these theories we use Henson's antichain of tournaments
\cite{HensonDigraphs}, in the presentation of Cherlin and Latka
\cite[Definitions 5.1 and 5.3, Remark 5.4]{CherlinLatka}.

\begin{lemma}\label{lem:antichain}
There are tournaments $T_n$, $n\ge7$, such that $T_m\hookrightarrow
T_n$ implies $m=n$.
\end{lemma}
\begin{proof}
On $\{1,\ldots,n\}$ direct the edges $i\to i+1$ and $1\to n$,
and direct every other edge from the larger vertex to the smaller.
The directed triangles are the consecutive triples and the triples
$\{1,j,n\}$ for $3\le j\le n-2$. Indeed, away from the pair $\{1,n\}$,
a triple $i<j<k$ has $k\to i$, and forms a cycle precisely when
$j=i+1$ and $k=j+1$. For a triple through $\{1,n\}$ one checks the
two remaining arrows. Thus the pair $\{1,n\}$ lies in $n-4\ge3$
directed triangles, and every other pair lies in at most two.

An embedding $T_m\hookrightarrow T_n$ must therefore send the
ordered pair $(1,m)$ to $(1,n)$. In both tournaments reverse the
arrow between the first and last vertices. The same map still
preserves all arrows. Now every directed step that increases its
vertex label increases it by just one. The path
$1\to2\to\cdots\to m$ maps to a path from $1$ to $n$ of length
$m-1$. Thus $n-1\le m-1$, and injectivity gives $m\le n$.
\end{proof}

\begin{corollary}\label{cor:continuum}
There are $2^{\aleph_0}$ pairwise elementarily inequivalent countably
infinite homogeneous oriented graphs with the finite submodel
property over finite parameters. Each has an $\aleph_0$-categorical
theory.
\end{corollary}
\begin{proof}
For $I\subseteq\{7,8,\ldots\}$ take
$\mathcal T_I=\{T_n:n\in I\}$. The sentence asserting that $T_m$
embeds in $D_{\mathcal T_I}$ holds exactly when $m\notin I$.
Indeed, in that case $T_m$ omits every member of $\mathcal T_I$
by Lemma~\ref{lem:antichain}, hence belongs to the age. These
sentences distinguish the theories. Lemma~\ref{lem:generic} gives
homogeneity and uniqueness of the countable model, and
Theorem~\ref{thm:digraph} gives the finite submodels.
\end{proof}

\subsection{Omitting a fixed tournament}

Fix a finite tournament $T$. Cherlin's Problem~4 asks when the
finite tournaments omitting $T$ are well-quasi-ordered by
embeddability \cite[Introduction, Problem~4]{Cherlin}. Since a
proper subtournament has fewer vertices, this is equivalent to the
absence of an infinite antichain. Latka \cite{Latka} determined
exactly which $T$ have this property. See also Cherlin and Latka
\cite[p.~258 and \S3]{CherlinLatka}.

Cherlin related this order to the number of homogeneous directed
graphs satisfying prescribed constraints \cite[\S3, discussion of
Problems~15 and~16]{Cherlin}. We recall his counting argument for a
single forbidden tournament. Theorem~\ref{thm:digraph} shows why
the same dichotomy holds under the additional requirement of
pseudofiniteness. Every generic oriented graph $D_{\mathcal T}$
used in the argument has the finite submodel property over finite
parameters.

\begin{proposition}\label{prop:fixed-tournament}
Let $T$ be a finite tournament of order at least two. If the finite
tournaments omitting $T$ are well-quasi-ordered by embeddability,
then at most countably many of the structures $D_{\mathcal T}$
omit $T$, up to isomorphism. Otherwise $2^{\aleph_0}$ pairwise
elementarily inequivalent $D_{\mathcal T}$ omit $T$ and have the
finite submodel property over finite parameters.
\end{proposition}
\begin{proof}
Suppose first that the order is a well-quasi-order and that
$D_{\mathcal T}$ omits $T$. Among the finite tournaments omitting
$T$, let $\mathcal B$ consist of the minimal ones that do not embed
in $D_{\mathcal T}$, up to isomorphism. They form an antichain, so
$\mathcal B$ is finite. An oriented graph belongs to the age of
$D_{\mathcal T}$ precisely when it is finite and omits $T$ and
every member of $\mathcal B$. Indeed, any finite oriented graph
outside the age contains a tournament in $\mathcal T$. If the graph
omits $T$, that tournament contains a member of $\mathcal B$.
There are only countably many choices for the finite set $\mathcal B$,
and the age determines the limit up to isomorphism.

Conversely, let $(S_i)_{i<\omega}$ be an antichain of finite
tournaments omitting $T$. For $I\subseteq\omega$ put
$\mathcal T_I=\{T\}\cup\{S_i:i\in I\}$. Then $S_j$ embeds in
$D_{\mathcal T_I}$ exactly when $j\notin I$. As in the proof of
Corollary~\ref{cor:continuum}, this distinguishes the theories,
and Theorem~\ref{thm:digraph} gives the finite submodels.
\end{proof}

The same dichotomy holds among all countably infinite homogeneous
oriented graphs omitting $T$ if we require pseudofiniteness, or
even the finite submodel property over finite parameters. Indeed,
by Cherlin's classification \cite{CherlinClassification}, all but
countably many countable homogeneous oriented graphs are of the
form $D_{\mathcal T}$ \cite[\S2, following Problem~7]{Cherlin}.

\section{Pseudofinite countably categorical structures}\label{sec:order}

In 1998 Kim and Pillay conjectured that every pseudofinite
$\aleph_0$-categorical theory is simple \cite{KimPillay}.
Shelah suggested $T_{\mathrm{feq}}^*$, the theory of a generic
parameterized family of equivalence relations, as a counterexample.
Kruckman proved that this nonsimple theory is pseudofinite
\cite[\S1 and Theorem 4.5]{Kruckman}. At the suggestion of
N.~Ramsey, he proposed replacing simplicity by $\mathrm{NSOP}_1$
\cite[Conjecture 1.4 and acknowledgments]{Kruckman}.

Carter's 2026 construction \cite[Theorem 1.1]{Carter} shows that
$H_3$ is pseudofinite by Proposition~\ref{prop:graph-translation}.
Shelah had shown in 1996 that $\operatorname{Th}(H_3)$ has
$\mathrm{SOP}_3$ and is $\mathrm{NSOP}_4$ \cite[Claim 2.8(2)]{Shelah}.
Since $\mathrm{SOP}_3$ implies $\mathrm{SOP}_1$ \cite[\S1]{Kruckman},
$H_3$ refutes the revised conjecture.

\begin{definition}\label{def:order}
For $n\ge3$, a formula $\varphi(\bar x,\bar y)$ witnesses
$\mathrm{SOP}_n$ for $T$ if in some model of $T$ there are tuples
$(\bar a_i)_{i<\omega}$ with $\varphi(\bar a_i,\bar a_j)$ for
$i<j$, but no tuples $\bar b_0,\ldots,\bar b_{n-1}$ with
$\varphi(\bar b_i,\bar b_{i+1})$ for every $i$ modulo $n$.
We allow finitely many fixed parameters. A theory is
$\mathrm{NSOP}_n$ if there is no such formula.
\end{definition}

\begin{remark}\label{rem:fsop}
A pseudofinite $\aleph_0$-categorical theory in a countable language
has neither the strict order property \cite[Proposition 1.3]{Kruckman}
nor Shelah's finitary strong order property (FSOP)
\cite[Definition 2.2(2)]{Shelah}. Indeed, a witness to FSOP consists
of a decreasing sequence of formulas in the same two finite tuples
of variables. Their intersection contains an infinite chain and
has no directed cycle, since each cycle length is excluded at some
stage. Work in a countable elementary submodel containing the chain
and the fixed finite tuple of parameters, if any. The transitive
closure is a strict partial order. It is invariant under automorphisms
fixing the parameters, hence definable over them by the
Ryll--Nardzewski theorem.

For any such definable order, some orbit over the parameters meets
the chain infinitely often. Choose two elements of this orbit with
$a<b$. An automorphism fixing the parameters can take $a$ to any
element of the orbit, so each element has a strictly larger element
in the same orbit. The orbit is definable. Its nonemptiness and
absence of a maximal element, together with the strict partial order
axioms, give a sentence with no finite model after existentially
quantifying the parameters.
\end{remark}

The argument of Remark~\ref{rem:fsop} does not bound the length of
a shortest cycle independently of the formula. For the limits in
Theorem~\ref{thm:main}, Conant proved
that every definable relation with an infinite chain admits a closed
walk of length four
\cite[Example 3.2(1), Proposition 3.4 and Theorem 4.4]{Conant}.
We reproduce Conant's four-cycle argument directly for relational
structures, allowing $L$ to be any countable relational language.

\begin{theorem}\label{thm:qe-bound}
Let $L$ be a countable relational language and let $M$ be an
$L$-structure whose age has free amalgamation.
If $T=\operatorname{Th}(M)$ eliminates quantifiers, then $T$ is
$\mathrm{NSOP}_4$. In particular this holds for every $\aleph_0$-categorical
Fra\"iss\'e limit of a free amalgamation class in a countable
relational language.
\end{theorem}
\begin{proof}
Let $\cK_T$ consist of the finite structures that embed in a model
of $T$. If $L$ is infinite, a complete atomic diagram on finitely
many elements can be infinite, so we cannot assume that every
member of $\cK_T$ embeds in $M$. We first show that $\cK_T$ has
free amalgamation.

Take $B_1,B_2\in\cK_T$ with common substructure $A=B_1\cap B_2$.
Fix a finite sublanguage $L_0\subseteq L$. Let
$\delta_i(\bar x,\bar y_i)$ describe the complete $L_0$-diagram of
$B_i$, including inequalities, where $\bar x$ enumerates $A$ in the
same order on both sides. The full quantifier-free type of this
enumeration determines the truth of
$\exists\bar y_i\,\delta_i(\bar x,\bar y_i)$ by quantifier
elimination. Each formula holds in a realization of its respective
$B_i$, so both hold of a single enumeration of $A$ in a model of $T$.
By completeness, some tuple in $M$ satisfies both formulas.

Take the two finite $L$-substructures of $M$ so obtained. Their
witnesses may overlap outside the common tuple. Take copies disjoint
off that tuple and freely amalgamate them in the age of $M$.
The result realizes the $L_0$-diagram of $B_1\oplus_A B_2$.
Every finite part of the $L$-diagram lies in such a sublanguage,
so compactness gives $B_1\oplus_A B_2\in\cK_T$.

Suppose $\varphi(\bar x,\bar y;\bar c)$ holds on all increasing
pairs of an infinite sequence. By Ramsey's theorem and compactness
we may take such a sequence $(\bar a_i)_{i<\omega}$ indiscernible
over $\bar c$ in an elementary extension. Write $a_i^r$ for the
$r$th entry of $\bar a_i$. Let $C$ consist of the entries of
$\bar c$ and the constant coordinates of the sequence.
The tuples are pairwise disjoint outside $C$. Indeed, if
$a_i^r=a_j^s$ for some $i<j$, the same equality holds for every
increasing pair. For $i<j<k$ we have $a_i^r=a_k^s=a_j^r$, so the
$r$th coordinate is constant. The same argument with a common
earlier index, followed by indiscernibility, gives constancy of
the $s$th coordinate.

Take four copies $\bar b_0,\ldots,\bar b_3$ of the first tuple over
$C$, disjoint off $C$. Let $B_i$ consist of $C$ and the entries of
$\bar b_i$. On $B_i\cup B_{i+1}$ put the structure $D_i$ given by
the diagram of the first two tuples over $C$, in that order, with
indices modulo four. These diagrams agree on each $B_i$ since
$\bar a_0$ and $\bar a_1$ have the same type over $C$.

\begin{samepage}
The two free amalgams
\[
       D_0\oplus_{B_1}D_1 \qquad\text{and}\qquad D_2\oplus_{B_3}D_3
\]
agree on $B_0\cup B_2$. Neither adds a relation tuple meeting
both $B_0\setminus C$ and $B_2\setminus C$, so both restrict to
$B_0\oplus_C B_2$ there. Their free amalgam over this substructure
belongs to $\cK_T$ and realizes all four diagrams.\par
\end{samepage}

Embed this last amalgam in a model of $T$ and write $\bar c'$ for
the image of $\bar c$. Quantifier elimination gives
$\varphi(\bar b_i,\bar b_{i+1};\bar c')$ for all four pairs, identifying
the $\bar b_i$ with their images. It also gives
$\operatorname{tp}(\bar c')=\operatorname{tp}(\bar c)$. The existence
of a four-cycle is a formula in these parameters, so it holds for
$\bar c$ in the original model.

Finally, in a countable $\aleph_0$-categorical structure there are
only finitely many orbits in each arity. In a homogeneous relational
structure any two distinct orbits differ on an atomic formula.
Thus for a countably categorical Fra\"iss\'e limit each orbit is
defined by a finite conjunction of literals. Every parameter-free
formula defines a union of these orbits, giving quantifier elimination.
\end{proof}

The example of $H_3$ makes this bound sharp for the limits in
Theorem~\ref{thm:main}.

\begin{remark}\label{rem:metric}
For $n\ge1$ let $\cK_n$ be the class of finite metric spaces with
nonzero distances in $\{1,\ldots,n\}$. We use the language
$L_n=\{R_1,\ldots,R_n\}$, where $R_i(x,y)$ means $d(x,y)=i$.
Write $U_n$ for the Fra\"iss\'e limit of $\cK_n$. In other words,
$U_n$ is the countable metric space with these distances in which
every one-point extension in $\cK_n$ of a finite subspace is
realized over that subspace.
For $n\ge3$, $\operatorname{Th}(U_n)$ has $\mathrm{SOP}_n$
and is $\mathrm{NSOP}_{n+1}$
\cite[Example 3.7.20(2)(ii)]{ConantThesis}. Since $U_4$ is
$\aleph_0$-categorical, the first alternative of
Conjecture~\ref{conj:nsop4} would imply that $U_4$ is not
pseudofinite. Failure of pseudofiniteness for $U_4$ is equivalent
to the existence of a $k$ for which no member of $\cK_4$ satisfies
$\mathrm{Ext}_k(\cK_4)$. Indeed, for fixed $k$ the metric
and extension axioms form a finite list. Conversely, given finite
models of these lists for every $k$, the back-and-forth argument
of Lemma~\ref{lem:rank} gives pseudofiniteness. That argument uses
only the extension property of the limit.
For every $n\ge4$ a sphere of radius two in $U_n$ is a definable
copy of $U_4$ over its center, as in the proof of
Proposition~\ref{prop:metric-transfer}.
Thus failure of pseudofiniteness at $4$ would imply failure at every
larger index.

The spaces $U_1,U_2,U_3$ have the finite submodel property
(Appendix~\ref{app:metric}).

Proposition~\ref{prop:metric-transfer} shows that either there is a
greatest $n\ge3$ for which $U_n$ is pseudofinite or every $U_n$ is
pseudofinite. The second possibility is compatible with
Remark~\ref{rem:fsop}. Indeed, the formulas witnessing
$\mathrm{SOP}_n$ and the lengths of their tuples may vary with $n$.
FSOP requires a single
type-definable acyclic relation on tuples of fixed finite length
with an infinite chain. For example, the rational Urysohn sphere has every
$\mathrm{SOP}_n$ and is $\mathrm{NFSOP}$
\cite[Example 3.7.20(2)(i)]{ConantThesis}. Moreover, if every $U_n$
is pseudofinite, Proposition~\ref{prop:simultaneous} gives a single
pseudofinite $\aleph_0$-categorical structure with all these
$\mathrm{SOP}_n$ and without FSOP.
\end{remark}

Motivated by these examples and the earlier conjectures, we propose
the following dichotomy.

\begin{conjecture}\label{conj:nsop4}
Either every pseudofinite $\aleph_0$-categorical theory in a
countable language is $\mathrm{NSOP}_4$, or there is a single
pseudofinite $\aleph_0$-categorical theory in a countable language
with $\mathrm{SOP}_n$ for every $n\ge3$.
\end{conjecture}

The next example shows why countable categoricity matters even
when the age has free amalgamation.

\begin{proposition}\label{prop:colored-order}
There is a free amalgamation class in a countable relational language
whose Fra\"iss\'e limit is pseudofinite and has the strict order
property.
\end{proposition}
\begin{proof}
We first choose the linear order that will index the predicates.
Let $S$ be the set of $\{<\}$-sentences true in every nonempty
finite linear order. Add constants $c_i$ for $i<\omega$ and the
sentences $c_i<c_{i+1}$. Each finite fragment has a model in a
sufficiently long finite linear order. By compactness and downward
L\"owenheim--Skolem there is a countable model. Let $I$ be its
reduct to $\{<\}$, and continue to write $c_i$ for the elements
named in the expansion.

The sequence $(c_i)_{i<\omega}$ shows that $I$ is infinite.
To see that $I$ is pseudofinite, let $I\models\theta$ for an
order sentence $\theta$. If no finite linear order satisfied
$\theta$, then $\neg\theta$ would belong to $S$. This contradicts
$I\models S$.

For any nonempty finite or countably infinite linear order $K$,
let $L_K$ consist of unary predicates $(P_i)_{i\in K}$ and a
binary relation $E$.
Consider the finite $L_K$-structures in which each vertex $x$
belongs to exactly one $P_i$, and write $\ell(x)=i$. Require
$E(x,y)$ to imply $\ell(x)<\ell(y)$. These conditions are hereditary
and are preserved by free amalgamation, since every edge of the
amalgam lies on one side. There are countably many isomorphism
types. Denote the Fra\"iss\'e limit by $M_K$.

In $M_I$ we have
\[
  \exists z\,(E(x,z)\land E(z,y))
  \quad\Longleftrightarrow\quad
  \exists i\in I\ \bigl(\ell(x)<i<\ell(y)\bigr).
\]
Indeed, $\ell(z)$ must lie strictly between the two levels.
Conversely, at any intermediate level the two indicated edges
define a one-point extension over $\{x,y\}$. The right side defines
an irreflexive transitive relation. Choosing $a_i\in P_{c_{2i}}$
gives an infinite chain, since $c_{2i+1}$ lies between $c_{2i}$
and $c_{2j}$ whenever $i<j$. The nonempty predicates $P_i$ also
distinguish infinitely many $1$-types, so $M_I$ is not
$\aleph_0$-categorical.

It remains to prove that $M_I$ is pseudofinite. Fix a sentence
$\sigma$ true in $M_I$, let $d$ be its quantifier rank, and list
the distinct indices of the predicates occurring in $\sigma$ as
$\bar i=(i_1,\ldots,i_m)$. We claim that there is a finite linear
order $J$ with a tuple $\bar j$ such that
\[
                         (I,\bar i)\equiv_d(J,\bar j).
\]
In the order language with $m$ constants there are only finitely
many sentences of rank at most $d$ up to equivalence. Let
$\delta(\bar u)$ be the conjunction of representatives true in
$(I,\bar i)$, with variables replacing the constants. Since
$I\models\exists\bar u\,\delta(\bar u)$, we may conjoin the axioms
for a nonempty linear order and apply pseudofiniteness of $I$.
This gives a finite linear order $J$ and a tuple $\bar j$ satisfying
$\delta$. The conjunction decides every sentence of rank at most
$d$, including the inequalities between the named elements.

Compare the reducts of $M_I$ and $M_J$ to $E$ and the $m$ named
predicates, identifying $P_{i_s}$ with $P_{j_s}$. In the $d$-round
Ehrenfeucht--Fra\"iss\'e game, play the level of each chosen vertex
in the corresponding game on $(I,\bar i)$ and $(J,\bar j)$.
The winning strategy there matches levels preserving equality,
order and the named indices. For a previously chosen vertex repeat
its match. For a new vertex prescribe its level and copy all
incidences and nonincidences with the earlier vertices, in both
directions. Every prescribed edge still goes from a lower to a
higher level. The one-point extension property therefore supplies
a fresh vertex realizing this extension. This works for moves on
either side and preserves the partial isomorphism at each round.

Thus $M_J$ satisfies the sentence obtained from $\sigma$ by
renaming the predicates. Since $J$ is finite, $L_J$ is finite and
Theorem~\ref{thm:main} gives a finite model of this sentence.
Renaming the predicates back and interpreting unused predicates
as empty gives a finite $L_I$-model of $\sigma$.
\end{proof}

\begin{example}[The language restriction]\label{ex:uncountable}
For uncountable languages, uniqueness of the countable model and
pseudofiniteness no longer imply $\mathrm{NSOP}_4$.
Take an equivalence relation with one class of each finite size
$n\ge1$ and no other classes. Linearly order each class, leaving
different classes incomparable. For each $\eta\in 2^\omega$ add a
unary predicate selecting in every class of size $n$ the point
whose position, starting at zero, is given in binary by the first
$\lfloor\log_2 n\rfloor$ bits of $\eta$ (the empty word represents zero).

For each pair of predicates, the theory requires distinct choices in
every class above some finite size. An infinite class would therefore
contain uncountably many points. In a countable model each
finite class and all its positions are determined by the theory,
so the model is unique. For any sentence of rank $d\ge1$, restrict
to its finite language and group the classes by their
rank-$d$ theories in that language. There are finitely many groups.
Keep $d$ classes from each group, or all if there are fewer. This finite
union agrees through rank $d$, by matching new classes as they
occur and playing within each matched pair. Yet the order has
arbitrarily long chains, hence by compactness witnesses
$\mathrm{SOP}_4$ in an elementary extension.
\end{example}

\appendix
\section{Precedents for the finite extension theorem and its application}
\label{app:precedents}

We separate the antecedents of the construction in
Section~\ref{sec:section} from those of the passage to arbitrary
classes in Section~\ref{sec:transfer}.

\subsection{Realizing extensions in a finite member of the class}

Henson excluded the greatest vertex of each forbidden clique in
his countable construction \cite[\S2, Lemma 2.1]{HensonGraphs}.
For the finite construction we use Carter's argument in
\cite[Theorem 2.7, Claim 4]{Carter}. Suppose $a_i$ and $a_j$ are
two required neighbors of $w$ and $a_i$ does not point to $a_j$.
For each slot of $a_i$, Carter copies into slot $i$ of $w$ the two
cells of a test that fails on $a_j$, and into slot $j$ the cell of
$a_j$ inspected by that test. The test then fails on every pair
of targets of these slots. Adjacent targets have distinct labels and
hence occupy different slots. Thus a transitive tournament of order
$t-1$ among the targets of $w$ would give one among the required
neighbors.

Siniora and Solecki record Lemma~\ref{lem:obstruction} as folklore
and give an example of an injective homomorphism between irreducible
hypergraphs that fails to reflect a relation
\cite[Lemma 4.5 and Example 4.7]{SinioraSolecki}.
Maps inducing embeddings on irreducible substructures occur in
Hubi\v{c}ka and Ne\v{s}et\v{r}il \cite[Definition 2.3]{HubickaNesetril}.
Hodkinson and Otto extend a given finite structure $S$ to a finite
$E$ such that, for each clique of the Gaifman graph of $E$, some
automorphism of $E$ takes that clique into $S$
\cite[Theorem 9]{HodkinsonOtto}. Theorem~\ref{thm:bounded} also
requires extensions over bases that fail this clique hypothesis.
In $H_3$, for instance, two nonadjacent vertices must have a common
neighbor.

Lemma~\ref{lem:section} supplies a single finite $W$ with a section
over each $A\subseteq W$ of size at most $k$ for every one-point
extension $B=Ab$ with $\{b\}\in\cK$. In addition to
Carter's failed tests, the construction copies the tables, the tests
named by their absence instructions and the cells inspected by those
tests. This preserves both the truth and the falsity of each relation
on an irreducible substructure. It allows
Theorem~\ref{thm:bounded} to retain a copy of $B$ over $A$ whenever
$B\in\cK$. The auxiliary digraph in Lemma~\ref{lem:types} is available
from Anbalagan et al.\ \cite[Theorem 11]{Anbalagan}. The tree proof
has antecedents in L\'echine and Seiller's construction
\cite[\S5.2, Definition 5.3 and Lemma 3]{LechineSeiller} and in the
use of truncated terms to exclude short cycles by B\'ar\'any, Gottlob
and Otto \cite[\S3.1, Lemma 3.6(iv)]{BaranyGottlobOtto}.

\subsection{Restricting the size of the obstructions}

Let $U_{\cK,d}$ consist of the sentences true throughout $\cK$ of the form
$\forall x_1\cdots\forall x_m\,\psi$, with $m\le d$ and $\psi$
quantifier-free. This is the universal part specified in
Kruckman's Definition~2.5 \cite{Kruckman}. Its finite models are
precisely the members of $\mathcal D_d$ from
Definition~\ref{def:truncation}. Indeed, the failure of such a sentence is
witnessed on at most $d$ elements. Conversely, for each retained
obstruction $Q$, the sentence excluding the quantifier-free type
of an enumeration of $Q$ belongs to $U_{\cK,d}$.
Kruckman's theory $T_{\cK,d}$ also imposes all one-point extension
axioms for $\cK$, with no bound on the base. Under basic disjoint
$n$-amalgamation for $2\le n\le d$, he obtains finite models of its
finite fragments. These models may lie outside $\cK$, but each of
their substructures on at most $d$ elements belongs to $\cK$
\cite[Theorem 3.10, bounded case of the proof]{Kruckman}.

For triangle-free graphs even basic disjoint $3$-amalgamation fails.
The diagrams prescribing an edge on each of the three pairs agree
on their intersections, but any simultaneous realization would
contain a triangle. Kruckman also rules out a Fra\"iss\'e expansion
with both disjoint $2$- and $3$-amalgamation
\cite[Proposition 4.4]{Kruckman}. Theorem~\ref{thm:bounded} only
requires the realization of a one-point extension when its entire
diagram belongs to the class. In particular it never requires a
common neighbor of the endpoints of an edge in a triangle-free graph.

Proposition~\ref{prop:truncation} applies Theorem~\ref{thm:bounded}
to $\mathcal D_d$ itself. The finitely many retained irreducibles
are exactly its minimal obstructions. The resulting extensions over
at most $d-1$ elements suffice for the rank-$d$ back-and-forth argument.
Carter works with a fixed forbidden clique throughout his extension
proof and obtains a graph in the original class
\cite[\S2.4, Theorem 2.7 and Corollary 2.8]{Carter}.
To extend partial automorphisms of a digraph $A$, Herwig retains
the forbidden tournaments of order at most $|A|$ and adds \emph{all}
tournaments of order $|A|+1$ to the forbidden list. He thus obtains
a subclass of the original class. This is the precedent for
$\mathcal E_q\subseteq\cK$ in Definition~\ref{def:binary-class}
and Proposition~\ref{prop:binary}
\cite[proof of Theorem 4(a), p.~11]{Herwig}.

\section{The metric spaces in Remark~\ref{rem:metric}}\label{app:metric}

We show that $U_1,U_2,U_3$ have the finite submodel property.
In the full language $L_n$ even the free amalgam of two singletons
over $\varnothing$ fails to be a metric space, since no $R_i$ holds
between the two points. We therefore omit one distance relation
and define it from the others. For $U_1$ this leaves a pure set,
since $R_1(x,y)$ means $x\ne y$. For $U_2$ keep only $R_1$.
Every simple graph gives a metric by assigning distance one to edges
and two to distinct nonadjacent pairs, since $2\le 1+1$. Thus the
reduct of $U_2$ is the countable random graph.

For $U_3$ use Conant's presentation in the language $\{R_1,R_3\}$
\cite[Example 3.2(1)(iii)]{Conant}. The age of this reduct consists
of finite structures with two disjoint symmetric irreflexive
relations satisfying
\[
       R_1(x,y)\land R_1(y,z)\ \longrightarrow\ \neg R_3(x,z).
\]
Indeed, on putting
\[
 R_2(x,y)\ \longleftrightarrow\
 x\ne y\land\neg R_1(x,y)\land\neg R_3(x,y),
\]
the only possible violation of the triangle inequality has sides
$1,1,3$. In a free amalgam every pair of points on opposite sides
outside the base has distance two. A triangle meeting both
complements therefore has a side of length two, so it cannot have
sides $1,1,3$.

Thus in each case the age of the reduct has free amalgamation.
The reduct is homogeneous because every isomorphism of finite
substructures preserves the omitted relation by its definition
and hence extends to an automorphism of $U_n$. Given a sentence
true in $U_n$, replace the omitted relation by its definition.
By Corollary~\ref{cor:parameters} the translated sentence holds in
a finite substructure of the reduct. Restoring the omitted distance
on this same set gives a finite subspace of $U_n$ satisfying the
original sentence.

For $U_4$ none of the four reducts obtained by omitting a single
relation $R_j$ has an age with free amalgamation.
Freely amalgamating two two-point spaces over a common point would
assign distance $j$ to their two remaining points. If $j\le2$,
choose the original distances to be $1$ and $4$. If $j\ge3$,
choose them both to be $1$. In either case the triangle inequality
fails.

Theorem~\ref{thm:qe-bound} gives a more general obstruction.
No limit as in Theorem~\ref{thm:main} can define the four distance
relations of a copy of $U_4$ on its universe. Indeed, by countable
categoricity we can take a chain witnessing $\mathrm{SOP}_4$ in
$U_4$ itself. Replacing the distance predicates in the witnessing
formula by their definitions would preserve the chain and exclude
every closed walk of length four in the limit. This would contradict
Theorem~\ref{thm:qe-bound}. Whether $U_4$ is pseudofinite remains
undecided by this argument.

We next compare the spaces $U_n$ at different distance bounds, then
interpret all of them for $n\ge3$ in a single countably categorical
structure.

\begin{proposition}\label{prop:metric-transfer}
If $N\ge 2m$ and $U_N$ is pseudofinite, then both $U_{2m}$ and
$U_m$ are pseudofinite.
Consequently, if $U_n$ is pseudofinite for arbitrarily large $n$,
then it is pseudofinite for every $n\ge1$.
\end{proposition}
\begin{proof}
First fix $p\in U_N$. The sphere $S=\{x:d(x,p)=m\}$ is a copy
of $U_{2m}$. Its diameter is at most $2m$. Any one-point metric
extension of a finite subset of $S$ with distances at most $2m$
extends over $p$ by assigning the new point distance $m$ from $p$.
The added triangles have sides $m,m,t$ with $t\le2m$. The extension
property of $U_N$ now gives the required point in $S$.

On $S$ put $\rho(x,y)=\lceil d(x,y)/2\rceil$. This is a metric
by subadditivity. L\'opez-Abad and Nguyen Van Th\'e use the same
rounding operation on the rational Urysohn sphere
\cite[proof of Proposition 3]{LopezNguyen}. Here we claim that
$(S,\rho)$ is a copy of $U_m$. Let $A\subseteq S$ be finite and
nonempty and let $f:A\to\{1,\ldots,m\}$ give the distances in a
one-point extension of $(A,\rho)$. Then
$|f(a)-f(b)|\le\rho(a,b)\le f(a)+f(b)$. To lift $f$ to a
one-point extension for $d$, put
\[
               g(a)=\min_{b\in A}\bigl(2f(b)+d(a,b)\bigr).
\]
Taking $b=a$ gives $g(a)\le2f(a)$. For every $b$ we have
$2f(a)-2f(b)\le 2\rho(a,b)\le d(a,b)+1$, so
$2f(a)-1\le g(a)$. In particular $\lceil g(a)/2\rceil=f(a)$.
The triangle inequality for $d$ gives $|g(a)-g(a')|\le d(a,a')$.
For the remaining inequality take minimizers $b,b'$ for $a,a'$.
Since $d(b,b')\le2\rho(b,b')\le2f(b)+2f(b')$, we have
\[
 d(a,a')\le d(a,b)+2f(b)+2f(b')+d(b',a')=g(a)+g(a').
\]
Thus $g$ is realized in $(S,d)$ and the same point realizes $f$
in $(S,\rho)$. The empty base is immediate.

For a sentence true in $U_{2m}$ or $U_m$, relativize its
quantifiers to $S$. In the latter case also replace each distance
$i$ by the disjunction of distances $2i-1$ and $2i$. Require $S$
to be nonempty, conjoin the metric axioms for $\cK_N$ and
existentially quantify $p$. The resulting sentence holds in $U_N$.
In any finite model of it, the sphere with the corresponding
distance satisfies the original sentence. Finally, an unbounded
set of indices supplies an $N\ge 2m$ for each $m$.
\end{proof}

\begin{proposition}\label{prop:simultaneous}
If every $U_n$ is pseudofinite, there is a pseudofinite
$\aleph_0$-categorical structure in a countable relational language
whose theory has $\mathrm{SOP}_n$ for every $n\ge3$ and is
$\mathrm{NFSOP}$.
\end{proposition}
\begin{proof}
Write $[X]^n$ for the $n$-element subsets of $X$. We use these
subsets to represent points of $U_n$, allowing different subsets
to represent the same point. Only finitely many $n$ occur on any
finite set.

Consider finite sets $X$ with a pseudometric $d_n$ on $[X]^n$ taking
values in $\{0,\ldots,n\}$ for each $n\ge3$. Distinct sets may have
distance zero. For $0\le i\le n$ a $2n$-ary relation says that
two injective $n$-tuples enumerate sets at distance $i$. It is
false if either tuple has a repeated entry.

This is a Fra\"iss\'e class. It is hereditary and has only finitely
many isomorphism types of each size. To amalgamate over $A$, take
the union disjoint off $A$. For each $n$ amalgamate the two
pseudometrics over $[A]^n$ by shortest paths, capping distances at
$n$ and using $n$ between disconnected components. No old distance
decreases, since an excursion through the other side can be replaced
by the distance between its endpoints in $[A]^n$. Give every new
$n$-set meeting both sides distance $n$ from every other $n$-set.
This also gives joint embedding over the empty set. The countable
limit $M$ is $\aleph_0$-categorical by homogeneity and the finiteness
of the number of diagrams in each arity.

The quotient of $[M]^n$ by distance zero is isometric to $U_n$.
Indeed, represent finitely many distinct quotient points by $n$-sets
and take their union $A$. To realize a one-point extension of these
points, first extend it over the whole finite quotient of $[A]^n$
by metric amalgamation. Adjoin $n$ fresh vertices whose set
represents the new point. In each pseudometric put every remaining
new set at maximum distance from every other set. Realize this extension in $M$ over
$A$. To interpret $U_n$, quantify over injective $n$-tuples, use
distance zero for equality and the $2n$-ary relations for distances.
This transfers $\mathrm{SOP}_n$ to $M$, since a chain lifts by choosing
representatives and a cycle would project to one in the quotient.

Fix $k\ge2$. For $3\le n\le k+1$ put $q_n=\binom{k+1}{n}$.
Pseudofiniteness of $U_n$ gives $F_n\in\cK_n$ satisfying
$\mathrm{Ext}_{q_n}(\cK_n)$, since the metric and extension axioms
in question form a finite list. On a set $X$ of size $s$, label
each $n$-set uniformly by a point of $F_n$, with all choices independent.
Pull back the distances along the label maps. For $n>k+1$ take
the zero pseudometric.

Fix $A\subseteq X$ with $|A|\le k$ and condition on all labels
inside $A$. For any prescribed one-point extension over $A$ and
any $x\in X\setminus A$, there is a choice of the labels on the
subsets of $Ax$ containing $x$ realizing this extension. Indeed, for $3\le n\le k+1$
the old labels embed the old metric quotient into $F_n$. Embed
the enlarged quotient over it one new point at a time, using the
extension axioms of $F_n$. Its size is at most $q_n$.
Assign each new $n$-set the label of its quotient point, including
when that point already had an old representative.

There are at most $2^k$ new subsets. Thus each $x$ succeeds with
conditional probability at least $p=(\max_{3\le n\le k+1}|F_n|)^{-2^k}>0$.
Distinct candidates use disjoint sets of new labels, so these events
are conditionally independent. Let $b_k$ bound the number of one-point
extensions over any such $A$. By the union bound the probability
that some extension is omitted is at most
\[
             b_k\sum_{j=0}^k\binom{s}{j}(1-p)^{s-j},
\]
which tends to zero as $s$ tends to infinity. Thus a finite member
of the age realizes all one-point extensions over at most $k$
elements. The back-and-forth proof of Lemma~\ref{lem:rank} applies
unchanged in this language, so $M$ is pseudofinite. Now
Remark~\ref{rem:fsop} gives $\mathrm{NFSOP}$.
\end{proof}

\section{Use of artificial intelligence}\label{app:ai}

The author was independently studying pseudofiniteness in model
theory when he read Carter's construction of finite models for the
Henson graphs. He saw how Carter's slots could be used to construct
finite models for free amalgamation classes and wrote a proof
sketch. The AI models Astra 6.2 and Astra 6.3 assisted in completing
the sketch and proofreading the results. AI also assisted with the proofs in Appendix~\ref{app:metric}. The author
subsequently revised the manuscript and takes responsibility for
the correctness of the mathematics.


\clearpage
\begingroup
\small
\begin{thebibliography}{99}
\raggedright
\setlength{\itemsep}{0.32em}
\setlength{\parskip}{0pt}
\bibitem{Anbalagan}
Y. Anbalagan, H. Huang, S. Lovett, S. Norin, A. Vetta and H. Wu,
\emph{Large supports are required for well-supported Nash equilibria},
APPROX/RANDOM 2015, \href{https://doi.org/10.4230/LIPIcs.APPROX-RANDOM.2015.78}{LIPIcs 40 (2015), 78--84}.
\bibitem{BaranyGottlobOtto}
V. B\'ar\'any, G. Gottlob and M. Otto, \emph{Querying the guarded fragment},
Log. Methods Comput. Sci. 10 (2014), no.~2, article~3.
\href{https://arxiv.org/abs/1309.5822}{arXiv:1309.5822}.
\bibitem{Carter}
D. Carter, \emph{Finite $k$-existentially complete triangle-free graphs
for all $k$}, preprint, 2026, version 2.
\href{https://arxiv.org/abs/2611.38718v2}{arXiv:2611.38718v2}.
\bibitem{Cherlin}
G. L. Cherlin, \emph{Combinatorial problems connected with finite
homogeneity}, in \emph{Proceedings of the International Conference
on Algebra, Part 3} (Novosibirsk, 1989), Contemp. Math. 131 (1992),
3--30.
\href{https://sites.math.rutgers.edu/~cherlin/Paper/1992CombProblems.pdf}{Author's manuscript}.
\bibitem{CherlinClassification}
G. L. Cherlin, \emph{The classification of countable homogeneous
directed graphs and countable homogeneous $n$-tournaments},
Mem. Amer. Math. Soc. 131 (1998), no.~621.
\href{https://doi.org/10.1090/memo/0621}{doi:10.1090/memo/0621}.
\bibitem{CherlinRevisited}
G. L. Cherlin, \emph{Two problems on homogeneous structures, revisited},
in \emph{Model Theoretic Methods in Finite Combinatorics},
Contemp. Math. 558 (2011), 319--415.
\href{https://doi.org/10.1090/conm/558/11055}{doi:10.1090/conm/558/11055}.
\bibitem{CherlinLatka}
G. L. Cherlin and B. J. Latka, \emph{Minimal antichains in
well-founded quasi-orders with an application to tournaments},
J. Combin. Theory Ser. B 80 (2000), 258--276.
\href{https://sites.math.rutgers.edu/~cherlin/Paper/1999MinAntichains.pdf}{Authors' text}.
\bibitem{ConantThesis}
G. Conant, \emph{Model theory and combinatorics of homogeneous metric
spaces}, Ph.D. thesis, University of Illinois at Chicago, 2015.
\href{https://homepages.math.uic.edu/~gconant/Math/conant_thesis.pdf\#page=125}{Author's manuscript}.
\bibitem{Conant}
G. Conant, \emph{An axiomatic approach to free amalgamation},
J. Symbolic Logic 82 (2017), 648--671.
\href{https://doi.org/10.1017/jsl.2016.42}{doi:10.1017/jsl.2016.42}.
\href{https://arxiv.org/abs/1505.00762v5}{Corrected version}.
\bibitem{EvenZoharLinial}
C. Even-Zohar and N. Linial, \emph{Triply existentially complete
triangle-free graphs}, J. Graph Theory 78 (2015), 305--317.
\href{https://doi.org/10.1002/jgt.21808}{doi:10.1002/jgt.21808}.
\bibitem{HensonGraphs}
C. W. Henson, \emph{A family of countable homogeneous graphs},
Pacific J. Math. 38 (1971), 69--83.
\href{https://msp.org/pjm/1971/38-1/pjm-v38-n1-p09-p.pdf}{Publisher's text}.
\bibitem{HensonDigraphs}
C. W. Henson, \emph{Countable homogeneous relational structures and
$\aleph_0$-categorical theories}, J. Symbolic Logic 37 (1972), 494--500.
\href{https://doi.org/10.2307/2272734}{doi:10.2307/2272734}.
\bibitem{Herwig}
B. Herwig, \emph{Many $\omega$-categorical structures have the small
index property}, preprint, 1995.
\href{https://arxiv.org/abs/math/9502206}{arXiv:math/9502206}.
\bibitem{HodkinsonOtto}
I. Hodkinson and M. Otto, \emph{Finite conformal hypergraph covers and
Gaifman cliques in finite structures}, Bull. Symbolic Logic 9 (2003), 387--405.
\href{https://www2.mathematik.tu-darmstadt.de/~otto/papers/HO.pdf}{Authors' text}.
\bibitem{HubickaNesetril}
J. Hubi\v{c}ka and J. Ne\v{s}et\v{r}il, \emph{All those Ramsey classes
(Ramsey classes with closures and forbidden homomorphisms)},
Adv. Math. 356 (2019), article~106791.
\href{https://doi.org/10.1016/j.aim.2019.106791}{doi:10.1016/j.aim.2019.106791}.
\bibitem{KimPillay}
B. Kim and A. Pillay, \emph{From stability to simplicity},
Bull. Symbolic Logic 4 (1998), 17--36.
\href{https://doi.org/10.2307/421004}{doi:10.2307/421004}.
\bibitem{Kruckman}
A. Kruckman, \emph{Disjoint $n$-amalgamation and pseudofinite
countably categorical theories}, Notre Dame J. Formal Logic 60
(2019), 139--160.
\href{https://doi.org/10.1215/00294527-2018-0025}{doi:10.1215/00294527-2018-0025}.
\href{https://arxiv.org/abs/1510.03539}{arXiv:1510.03539}.
\bibitem{Latka}
B. J. Latka, \emph{Finitely constrained classes of homogeneous
directed graphs}, J. Symbolic Logic 59 (1994), 124--139.
\href{https://doi.org/10.2307/2275255}{doi:10.2307/2275255}.
\bibitem{LechineSeiller}
U. L\'echine and T. Seiller, \emph{Kolmogorov time hierarchy and novelty
games}, preprint, 2024, revised 2025. The numbering is that of version~3.
\href{https://hal.science/hal-04539439v3}{HAL-04539439v3}.
\bibitem{LopezNguyen}
J. L\'opez-Abad and L. Nguyen Van Th\'e, \emph{The oscillation stability
problem for the Urysohn sphere: A combinatorial approach},
Topology Appl. 155 (2008), 1516--1530.
\href{https://arxiv.org/abs/0706.1326}{arXiv:0706.1326}.
\bibitem{Shelah}
S. Shelah, \emph{Toward classifying unstable theories},
Ann. Pure Appl. Logic 80 (1996), 229--255.
\href{https://doi.org/10.1016/0168-0072(95)00066-6}{doi:10.1016/0168-0072(95)00066-6}.
\bibitem{SinioraSolecki}
D. Siniora and S. Solecki, \emph{Coherent extension of partial
automorphisms, free amalgamation and automorphism groups},
J. Symbolic Logic 85 (2020), 199--223.
\href{https://doi.org/10.1017/jsl.2019.32}{doi:10.1017/jsl.2019.32}.
\href{https://arxiv.org/abs/1705.01888}{arXiv:1705.01888}.
\end{thebibliography}
\endgroup
\end{document}